\documentclass[10pt]{article}
\usepackage[paperwidth=210mm,paperheight=276mm,left=16mm,right=16mm,top=12mm,bottom=30mm,headheight=0pt,headsep=0pt]{geometry}
\usepackage{amsmath,amssymb,amscd,mathrsfs,mathtools}
\usepackage[T1]{fontenc}
\usepackage{stix2}
\usepackage{graphicx,enumitem,xurl}
\usepackage[hidelinks,bookmarksnumbered=true]{hyperref}
\allowdisplaybreaks[1]

\def\bc{\begin{center}}
\def\ec{\end{center}}

\makeatletter
\newcommand{\manualanchor}[2]{\phantomsection\begingroup\def\@currentlabel{#1}\label{#2}\endgroup}
\makeatother
\begin{document}
\begin{center}
{\Large\bfseries Solvability of Two Systems of Dual Quaternion Matrix Equations with Applications\par}
\vspace{1em}
{\normalsize Yang Wu, Jinxing Zhao\textsuperscript{*}, Ziyu Zhu and Yexiao Lei\par}
\vspace{0.6em}
School of Mathematics Sciences, Inner Mongolia University, Hohhot, P. R. China\par
\vspace{0.6em}
\textbf{Correspondence:} Jinxing Zhao (\href{mailto:zhjxing@imu.edu.cn}{zhjxing@imu.edu.cn})\par
\end{center}

\noindent\textbf{Abstract.} In this paper, we investigate the solvability of two systems of dual quaternion matrix equations, \((AX,\allowbreak CXD,\allowbreak FXG)=(B,\allowbreak E,\allowbreak H)\) and \((XA,\allowbreak DXC,\allowbreak GXF)=(B,\allowbreak E,\allowbreak H)\), using generalized inverses and matrix ranks. Necessary and sufficient conditions for consistency are established, and explicit expressions for the general solutions are derived. Several special cases are also considered. A numerical experiment is presented to validate the main results, and an application to color image encryption and decryption is explored.
\par
\vspace{0.6em}
\par
\vspace{0.6em}
\par

\section{Introduction}

\noindent Introduced by Hamilton (\hyperlink{ref:hamiltonwr1853}{1853}), the quaternion algebra
\begin{align*}
\mathbb{H} = \left\{  {{a}_{0} + {a}_{1}i + {a}_{2}j + {a}_{3}k \mid  {i}^{2} = {j}^{2} = {k}^{2} =  - 1,{ijk} =  - 1,{a}_{0},{a}_{1},{a}_{2},{a}_{3} \in  \mathbb{R}}\right\}  
\end{align*}
is a four-dimensional noncommutative division algebra over \(\mathbb R\), with applications in quantum mechanics (Adler \hyperlink{ref:adlersl1995}{1995}), signal processing (Jahanchahi et al. \hyperlink{ref:jahanchahiccheongtookcmandicdp2013}{2013}), and color image recovery (Miao and Kou \hyperlink{ref:miaojkouki2022}{2022}). Dual quaternions, originating in Clifford (\hyperlink{ref:cliffordwk1873}{1873}), extend this algebra through elements \(a+b\varepsilon\), where \(a,\allowbreak b\in\mathbb H\), \(\varepsilon\ne0\), \(\varepsilon^2=0\), and \(\varepsilon\) commutes with quaternions. Their representation of rotations and translations supports applications in hand-eye calibration (Daniilidis \hyperlink{ref:daniilidisk1999}{1999}; Zhu and Ng \hyperlink{ref:zhuhngmk2025}{2025}), robot control (Li et al. \hyperlink{ref:lixluqhuangzlik2025}{2025}), and multi-agent formation control (Qi and Cui \hyperlink{ref:qilqcuicf2024}{2024}; Qi et al. \hyperlink{ref:qilqwangxkluozy2023}{2023}), motivating the study of dual quaternion matrix equations.

A central problem is to characterize solvability and describe all solutions. The Moore--Penrose inverse (Penrose \hyperlink{ref:penroser1955}{1955}) and rank identities provide effective tools for quaternion matrix systems and Sylvester-type equations (He and Wang \hyperlink{ref:hezhwangqw2015}{2015}; Kyrchei \hyperlink{ref:kyrcheiii2018}{2018}; Liu et al. \hyperlink{ref:liulswangqwmehanyms2022}{2022}). Related developments are reviewed by Wang et al. (\hyperlink{ref:wangqwgaozhgaojl2025}{2025}) and Wang and Gao (\hyperlink{ref:wangqwgaojl2025}{2025}, \hyperlink{ref:wangqwgaojl2026}{2026}). Over the dual quaternion algebra, studies have addressed \(AXB=C\) (Chen et al. \hyperlink{ref:chenywangqwxielm2024}{2024}; Li et al. \hyperlink{ref:liyliyliuxshaon2026a}{2026a}), least-norm solutions and generalized inverses (Zhu et al. \hyperlink{ref:zhuljwangqwkouzl2025}{2025}; Gao et al. \hyperlink{ref:gaozhwangqwxielm2026}{2026}), structured solutions (Li et al. \hyperlink{ref:liyfwangqwgaozh2026b}{2026b}; Gao and Wang \hyperlink{ref:gaozhwangqw2026}{2026}), and Sylvester-type equations and iterative methods (Zhang et al. \hyperlink{ref:zhangyliytaorwangt2025}{2025}; Li and Wang \hyperlink{ref:licwangqw2026}{2026}; Cai et al. \hyperlink{ref:caixkeylicmac2026}{2026}). Zhu (\hyperlink{ref:zhux2026}{2026}) studied matrix equations over higher quaternions and applied the results to color image encryption and decryption.

For equations sharing a common unknown, Xie and Wang (\hyperlink{ref:xielmwangqw2025}{2025}) studied \(AX=B,\allowbreak \ XD=E\), while Jin et al. (\hyperlink{ref:jinlxwangqwxielm2025}{2025}) established solvability conditions and general solutions for \((AX,\allowbreak CXD)=(B,\allowbreak E)\) and \((XA,\allowbreak DXC)=(B,\allowbreak E)\). We extend these systems by adding a two-sided constraint:
\begin{align*}
\begin{cases}
AX=B,\\
CXD=E,\\
FXG=H,
\end{cases}
\tag{1.1}\label{1.1}
\end{align*}
and
\begin{align*}
\begin{cases}
XA=B,\\
DXC=E,\\
GXF=H,
\end{cases}
\tag{1.2}\label{1.2}
\end{align*}
where the coefficients are given dual quaternion matrices of compatible sizes and \(X\) is the common unknown. The additional equation imposes joint restrictions on the free parameters of the original subsystem, requiring further compatibility analysis.

Using Moore--Penrose inverses of ordinary quaternion matrices, orthogonal projectors, and block rank identities, we derive equivalent projector and rank conditions for consistency and explicit general solutions. Specialization yields corresponding results for \((AX,\allowbreak XD,\allowbreak FXG)=(B,\allowbreak E,\allowbreak H)\) and the \(\eta\)-Hermitian solutions of \((AX,\allowbreak XD,\allowbreak FXF^{\eta *})=(B,\allowbreak E,\allowbreak H)\). For related properties and applications of \(\eta\)-Hermitian quaternion matrices, see Cheong Took and Mandic (\hyperlink{ref:cheongtookcmandicdp2011}{2011}) and Cheong Took et al. (\hyperlink{ref:cheongtookcmandicdpzhangf2011}{2011}).

The remainder of this paper is organized as follows. Section 2 reviews dual quaternions and dual quaternion matrices and presents the necessary lemmas. Section 3 establishes necessary and sufficient conditions for the solvability of systems \eqref{1.1} and \eqref{1.2}, together with their general solutions in the consistent cases. Section 4 presents special cases and corollaries, including results on \(\eta\)-Hermitian solutions. Section 5 presents a numerical example to validate the main results of this study, while Section 6 explores the application of these results to color image encryption and decryption. Finally, Section 7 will summarize the main conclusions.

\section{Preliminary}
 \noindent In this section, we present the definitions of dual quaternions and dual quaternion matrices, along with their fundamental operations. Furthermore, we outline the essential lemmas that are needed to derive the key results of the paper.

Let \(\mathbb{{DQ}}\) represent the set of dual quaternions, and \({\mathbb{H}}^{m \times  n},\allowbreak \mathbb{D}{\mathbb{Q}}^{m \times  n}\) stand for the sets of all \(m \times  n\) matrices over quaternions and dual quaternions, respectively. For \(A \in  {\mathbb{H}}^{m \times  n}\), the symbol \(r\left( A\right)\) represents the rank of \(A,\allowbreak {A}^{ * }\) stands for the conjugate transpose of \(A\). The Moore--Penrose inverse of \(A\), denoted by \(A^\dagger\), is the unique matrix \(X\) satisfying \({AXA} = A,\allowbreak {XAX} = X,\allowbreak {\left( AX\right) }^{ * } = {AX}\) and \({\left( XA\right) }^{ * } = {XA}\) . Furthermore, let \({L}_{A} = I - {A}^{ \dagger  }A\) and \({R}_{A} = I - A{A}^{ \dagger  }.\)

\subsection{Dual quaternions}

The set of dual quaternions (Clifford \hyperlink{ref:cliffordwk1873}{1873}) can be expressed as follows:
\begin{align*}
\mathbb{D}\mathbb{Q} = \left\{  {c = {c}_{1} + {c}_{2}\epsilon  : {c}_{1},{c}_{2} \in  \mathbb{H},{\epsilon }^{2} = 0}\right\}  ,
\end{align*}
the standard and infinitesimal parts of \(c\) are represented by \({c}_{1}\) and \({c}_{2}\) respectively. Suppose \(a = {a}_{1} + {a}_{2}\epsilon\) and \(b = {b}_{1} + {b}_{2}\epsilon  \in  \mathbb{D}\mathbb{Q}\) , then the following holds:
\begin{align*}
&{a}^{ * } = {a}_{1}^{ * } + {a}_{2}^{ * }\epsilon,\\
& a + b = \left( {{a}_{1} + {b}_{1}}\right)  + \left( {{a}_{2} + {b}_{2}}\right) \epsilon ,\\
&{ab} = {a}_{1}{b}_{1} + \left( {{a}_{1}{b}_{2} + {a}_{2}{b}_{1}}\right) \epsilon .
\end{align*}

Since quaternions do not generally commute under multiplication, it follows that dual quaternions, which are an extension of quaternions, also do not commute under multiplication. In a similar manner, we can provide the definition of dual quaternion matrix along with several relevant properties.

\subsection{The definition of dual quaternion matrix}

 A dual quaternion matrix is denoted by \(A = {A}_{1} + {A}_{2}\epsilon  \in  \mathbb{D}{\mathbb{Q}}^{m \times  n}\), where \({A}_{1},\allowbreak {A}_{2} \in  {\mathbb{H}}^{m \times  n}\). For \(B = \; {B}_{1} + {B}_{2}\epsilon  \in  \mathbb{D}{\mathbb{Q}}^{m \times  n}\), if \({A}_{1} = {B}_{1}\) and \({A}_{2} = {B}_{2}\) are obeyed, then \(A = B\). The conjugate transpose of \(A\) is designated as \({A}^{ * } = {A}_{1}^{ * } + {A}_{2}^{ * }\epsilon\). Should \({A}^{ * } = A\) and \(A\) is a square dual quaternion matrix, it qualifies as a dual quaternion Hermitian matrix, with both its standard and infinitesimal parts being quaternion Hermitian matrices.

In a similar way to quaternions and dual quaternions, we can define addition and multiplication operations for dual quaternion matrices. Assume that \(A = {A}_{1} + {A}_{2}\epsilon  \in  {\mathbb{{DQ}}}^{m \times  n},\allowbreak  B = \; {B}_{1} + {B}_{2}\epsilon  \in  {\mathbb{{DQ}}}^{n \times  l},\allowbreak  C = {C}_{1} + {C}_{2}\epsilon  \in  {\mathbb{{DQ}}}^{m \times  n}\), then we have
\begin{align*}
A + C &= \left( {{A}_{1} + {C}_{1}}\right)  + \left( {{A}_{2} + {C}_{2}}\right) \epsilon,\\
{AB} &= {A}_{1}{B}_{1} + \left( {{A}_{1}{B}_{2} + {A}_{2}{B}_{1}}\right) \epsilon .
\end{align*}

The following definition and identities are given by Xie and Wang (\hyperlink{ref:xielmwangqw2025}{2025}).
If \(A = {A}_{1} + {A}_{2}\epsilon  \in  \mathbb{D}{\mathbb{Q}}^{n \times  n}\) , fulfills condition
\begin{align*}
A = {A}^{{\eta }^{ * }},
{A}^{{\eta }^{ * }} :=   - \eta {A}^{ * }\eta  =  - \eta {A}_{1}^{ * }\eta  + \left( {-\eta {A}_{2}^{ * }\eta }\right) \epsilon  = {A}_{1}^{{\eta }^{ * }} + {A}_{2}^{{\eta }^{ * }}\epsilon ,
\end{align*}
where \(\eta  \in  \{ i,\allowbreak  j,\allowbreak  k\}\), then the dual quaternion matrix \(A\) is termed an \(\eta\) -Hermitian matrix. Suppose that \(B=B_{1}+B_{2}\epsilon\in\mathbb{DQ}^{n\times n}\), the following identities are satisfied: \({\left( A + B\right) }^{{\eta }^{ * }} = {A}^{{\eta }^{ * }} + {B}^{{\eta }^{ * }};\) \({\left( AB\right) }^{{\eta }^{ * }} = {B}^{{\eta }^{ * }}{A}^{{\eta }^{ * }};\) \({\left( {A}^{{\eta }^{ * }}\right) }^{{\eta }^{ * }} = A .\)

\subsection{Some lemmas}

In the previous subsection, the definitions and related operations of dual quaternions and dual quaternion matrices have been introduced. To explore the solutions of the dual quaternion matrix equations \eqref{1.1} and \eqref{1.2}, we first present some lemmas.

The following lemma given by Penrose (\hyperlink{ref:penroser1955}{1955}) can be naturally extended to \(\mathbb{H}\).

\par\noindent\manualanchor{2.1}{Lemma 2.1}\textbf{Lemma 2.1} (Penrose \hyperlink{ref:penroser1955}{1955}) Given matrices \(A,\allowbreak  B\) , and \(C\) with appropriate sizes over \(\mathbb{H}\) , the quaternion matrix equation \(AXB=C\) is consistent if and only if the following conditions hold:
\begin{align*}
R_AC=0,CL_B=0.
\end{align*}
In such a case, the general solution is given by
\begin{align*}
X = {A}^{ \dagger  }C{B}^{ \dagger  } + {L}_{A}U + V{R}_{B},
\end{align*}
where \(U,\allowbreak  V\) are any matrices over \(\mathbb{H}\) with appropriate sizes.

\par\noindent\manualanchor{2.2}{Lemma 2.2}\textbf{Lemma 2.2} (Jin et al. \hyperlink{ref:jinlxwangqwxielm2025}{2025}) Let \(A = {A}_{1} + {A}_{2}\epsilon  \in  {\mathbb{{DQ}}}^{m \times  n},\allowbreak  B = {B}_{1} + {B}_{2}\epsilon  \in  {\mathbb{{DQ}}}^{m \times  t},\allowbreak  C = {C}_{1} + {C}_{2}\epsilon  \in \; \mathbb{D}{\mathbb{Q}}^{s \times  n},\allowbreak  D = {D}_{1} + {D}_{2}\epsilon  \in  \mathbb{D}{\mathbb{Q}}^{t \times  l},\allowbreak  E = {E}_{1} + {E}_{2}\epsilon \in \mathbb{D}{\mathbb{Q}}^{s \times  l}\) be known. Put
\begin{align*}
&A_{11}=R_{A_1}A_2L_{A_1},
B_{11}=R_{A_1}(B_2-A_2A_1^\dagger B_1),
A_{22}=C_1L_{A_1}L_{A_{11}},\\
&E_{11}=E_1-C_1A_1^\dagger B_1D_1
-C_1L_{A_1}A_{11}^\dagger B_{11}D_1,\\
&E_{22}=A_1^\dagger B_1+L_{A_1}A_{11}^\dagger B_{11}
+L_{A_1}L_{A_{11}}A_{22}^\dagger E_{11}D_1^\dagger,\\
&E_3=E_2-C_1E_{22}D_2-C_2E_{22}D_1
-C_1A_1^\dagger B_2D_1+C_1A_1^\dagger A_2E_{22}D_1,\\
&M_{00}=(C_2-C_1A_1^\dagger A_2)L_{A_1}L_{A_{11}}L_{A_{22}},
M_{11}=C_1L_{A_1},\\
&N_1=R_{D_1}D_2,N_{11}=N_1L_{D_1},
M_{22}=R_{M_{11}}M_{00}.
\end{align*}
Then the following statements are equivalent:

(1) The dual matrix system of equations  \((AX,\allowbreak CXD)=(B,\allowbreak E)\)  is solvabl.

(2) 
\begin{align*}
&R_{A_1}B_1=0,\allowbreak  R_{A_{11}}B_{11}=0,\allowbreak E_1L_{D_1}=0,\allowbreak  R_{A_{22}}E_{11}=0,\\
&\allowbreak R_{A_{22}}E_3L_{D_1}=0,\allowbreak E_3L_{D_1}L_{N_{11}}=0,\allowbreak R_{M_{22}} R_{M_{11}}E_3=0.
\end{align*}

(3)
\begin{align*}
&r \left(\begin{array}{ll} {A}_{1} & {B}_{1} \end{array}\right) = r\left( {A}_{1}\right) ,
r \left(\begin{matrix} 0 & {A}_{1} & {B}_{1} \\  {A}_{1} & {A}_{2} & {B}_{2} \end{matrix}\right) = r\left( \begin{matrix} 0 & {A}_{1} \\  {A}_{1} & {A}_{2} \end{matrix}\right) ,\\
&r\left( \begin{array}{l} {E}_{1} \\  {D}_{1} \end{array}\right)  = r\left( {D}_{1}\right) ,
r\left( \begin{matrix} 0 & {C}_{1} & {E}_{1} \\  {A}_{1} & {A}_{2} & {B}_{2}{D}_{1} \\  0 & {A}_{1} & {B}_{1}{D}_{1} \end{matrix}\right)  = r\left( \begin{matrix} 0 & {A}_{1} \\  {A}_{1} & {A}_{2} \\  0 & {C}_{1} \end{matrix}\right) ,\\
&r\left( \begin{matrix} 0 & {B}_{1}{D}_{2} & {A}_{1} \\  {A}_{1} & {B}_{2}{D}_{2} & {A}_{2} \\  0 & {E}_{2} & {C}_{1} \\  0 & {D}_{1} & 0 \end{matrix}\right)  = r\left( \begin{matrix} 0 & {A}_{1} \\  {A}_{1} & {A}_{2} \\  0 & {C}_{1} \end{matrix}\right)  + r\left( {D}_{1}\right) ,\\
&r\left( \begin{matrix} 0 & {D}_{1} \\  {D}_{1} & {D}_{2} \\  {E}_{1} & {E}_{2} \end{matrix}\right)  = r\left( \begin{matrix} 0 & {D}_{1} \\  {D}_{1} & {D}_{2} \end{matrix}\right) ,\\
&r\left( \begin{matrix} 0 & {A}_{1} & {A}_{2} & {B}_{2}{D}_{1} + {B}_{1}{D}_{2} \\  0 & 0 & {A}_{1} & {B}_{1}{D}_{1} \\  {A}_{1} & 0 & {A}_{2} & {B}_{2}{D}_{1} \\  0 & 0 & {C}_{1} & {E}_{1} \\  0 & {C}_{1} & {C}_{2} & {E}_{2} \end{matrix}\right)  = r\left( \begin{matrix} 0 & {A}_{1} & {A}_{2} \\  0 & 0 & {A}_{1} \\  {A}_{1} & 0 & {A}_{2} \\  0 & 0 & {C}_{1} \\  0 & {C}_{1} & {C}_{2} \end{matrix}\right) .
\end{align*}
In this case, the general solution to the system is given by
\begin{align*}
X_1&=E_{22}+L_{A_1}L_{A_{11}}L_{A_{22}}W_1
+L_{A_1}L_{A_{11}}W_2R_{D_1},\\
X_2&=A_1^\dagger(B_2-A_2X_1)+L_{A_1}W_3,\\
W_1&=M_{22}^\dagger R_{M_{11}}E_3D_1^\dagger
+L_{M_{22}}V_1+V_2R_{D_1},\\
W_2&=A_{22}^\dagger E_3L_{D_1}N_{11}^\dagger
+L_{A_{22}}V_3+V_4R_{N_{11}},\\
W_3&=M_{11}^\dagger(E_3-A_{22}W_2N_1-M_{00}W_1D_1)D_1^\dagger
+L_{M_{11}}V_5+V_6R_{D_1}.
\end{align*}
where \({V}_{1},\allowbreak {V}_{2},\allowbreak {V}_{3},\allowbreak {V}_{4},\allowbreak {V}_{5},\allowbreak {V}_{6}\) are arbitrary matrices over \(\mathbb{H}\) with appropriate sizes.

The following lemma can be regarded as a special case of the result presented in Liu et al. (\hyperlink{ref:liulswangqwmehanyms2022}{2022}).

\par\noindent\manualanchor{2.3}{Lemma 2.3}\textbf{Lemma 2.3} (Liu et al. \hyperlink{ref:liulswangqwmehanyms2022}{2022}) Let \(A_i,\allowbreak B_i\ (i=1,\allowbreak 2,\allowbreak 3)\), and \(C\) be matrices with appropriate sizes over \(\mathbb H\). Suppose that
\begin{align*}
R_{A_2}A_1=0, R_{A_3}A_2=0,B_2L_{B_1}=0, B_3L_{B_2}=0.
\end{align*}
Then the following statements are equivalent:

(1) The matrix equation
\begin{align*}
A_1Y_1B_1+A_2Y_2B_2+A_3Y_3B_3=C
\tag{2.1}\label{2.1}
\end{align*}
over \(\mathbb H\) is consistent.

(2) \(R_{A_3}C=0,\allowbreak  CL_{B_1}=0,\allowbreak R_{A_1}CL_{B_2}=0,\allowbreak  R_{A_2}CL_{B_3}=0.\)

(3)
\begin{align*}
&r\begin{pmatrix}A_3&C\end{pmatrix}=r(A_3),
r\begin{pmatrix}B_1\\C\end{pmatrix}=r(B_1),
\\
&r\begin{pmatrix}C&A_1\\B_2&0\end{pmatrix}=r(A_1)+r(B_2),
r\begin{pmatrix}C&A_2\\B_3&0\end{pmatrix}=r(A_2)+r(B_3).
\end{align*}
In this case, put \(M=R_{A_2}A_3,\allowbreak N=R_{A_1}A_2\). The general solution to \eqref{2.1} can be expressed as follows:
\begin{align*}
&Y_3=M^\dagger R_{A_2}CB_3^\dagger+L_MV_1+V_2R_{B_3},\\
&Y_2=N^\dagger R_{A_1}(C-A_3Y_3B_3)B_2^\dagger
+L_NV_3+V_4R_{B_2},\\
&Y_1=A_1^\dagger(C-A_2Y_2B_2-A_3Y_3B_3)B_1^\dagger
+L_{A_1}V_5+V_6R_{B_1}.
\end{align*}
where \(V_1,\allowbreak V_2,\allowbreak V_3,\allowbreak V_4,\allowbreak V_5,\allowbreak V_6\) are arbitrary matrices over \(\mathbb H\) with appropriate sizes.

\par\noindent\manualanchor{2.4}{Lemma 2.4}\textbf{Lemma 2.4} (Kyrchei \hyperlink{ref:kyrcheiii2018}{2018}) Let \(A_i,\allowbreak B_i\ (i=1,\allowbreak 2)\), and \(C\) be matrices with appropriate sizes over \(\mathbb{H}\). Set
\begin{align*}
M=R_{A_1}A_2, N=B_2L_{B_1}, S=A_2L_M,Z_0=M^\dagger R_{A_1}CB_2^\dagger, C_0=CL_{B_1}-A_2Z_0N.
\end{align*}
Then the following descriptions are equivalent:

(1) The matrix equation
\begin{align*}
A_1X_1B_1+A_2X_2B_2=C
\tag{2.2}\label{2.2}
\end{align*}
over \(\mathbb{H}\) is consistent.

(2) \(R_{(A_1,\allowbreak A_2)}C=0,\allowbreak  CL_{\binom {B_1}{B_2}}=0,\allowbreak  R_{A_1}CL_{B_2}=0,\allowbreak  R_{A_2}CL_{B_1}=0.\)

(3)
\begin{align*}
&r\begin{pmatrix}A_1&A_2&C\end{pmatrix}=r\begin{pmatrix}A_1&A_2\end{pmatrix},
r\begin{pmatrix}B_1\\B_2\\C\end{pmatrix}=r\begin{pmatrix}B_1\\B_2\end{pmatrix},
\\
&r\begin{pmatrix}C&A_1\\B_2&0\end{pmatrix}=r(A_1)+r(B_2),
r\begin{pmatrix}C&A_2\\B_1&0\end{pmatrix}=r(A_2)+r(B_1).
\end{align*}
In this case, the general solution to \eqref{2.2} can be expressed as follows:
\begin{align*}
X_2&=Z_0+L_MS^\dagger C_0N^\dagger
+L_ML_SV_1+L_MV_2R_N+V_3R_{B_2},\\
X_1&=A_1^\dagger(C-A_2X_2B_2)B_1^\dagger+L_{A_1}V_4+V_5R_{B_1},
\end{align*}
where \({V}_{1},\allowbreak {V}_{2},\allowbreak {V}_{3},\allowbreak {V}_{4},\allowbreak {V}_{5}\) are arbitrary matrices with appropriate sizes.

The following lemma, originally given by Marsaglia and Styan (\hyperlink{ref:marsagliagstyangph1974}{1974}), admits a natural generalization to \(\mathbb{H}\) .

\par\noindent\manualanchor{2.5}{Lemma 2.5}\textbf{Lemma 2.5} (Marsaglia and Styan \hyperlink{ref:marsagliagstyangph1974}{1974}) Suppose that \(A \in  {\mathbb{H}}^{m \times  n},\allowbreak  B \in  {\mathbb{H}}^{m \times  t},\allowbreak  C \in \; {\mathbb{H}}^{s \times  n},\allowbreak  D \in  {\mathbb{H}}^{p \times  t}\) , and \(E \in  {\mathbb{H}}^{s \times  l}\) , then we have the following rank equality:
\begin{align*}
r\left( \begin{matrix} A & B{L}_{D} \\  {R}_{E}C & 0 \end{matrix}\right)  = r\left( \begin{array}{lll} A & B & 0 \\  C & 0 & E \\  0 & D & 0 \end{array}\right)  - r\left( D\right)  - r\left( E\right) .
\end{align*}

\section{The solution of \texorpdfstring{\eqref{1.1}}{(1.1)} and \texorpdfstring{\eqref{1.2}}{(1.2)}}

\noindent Based on the lemmas provided above, the main results of this article can be derived as follows.

\par\noindent\manualanchor{3.1}{Theorem 3.1}\textbf{Theorem 3.1} Let the following dual quaternion matrices be given:\(A=A_1+A_2 \varepsilon \in\mathbb{DQ}^{m\times n},\allowbreak B=B_1+B_2 \varepsilon \in\mathbb{DQ}^{m\times t},\allowbreak C=C_1+C_2 \varepsilon \in\mathbb{DQ}^{s\times n},\allowbreak D=D_1+D_2 \varepsilon \in\mathbb{DQ}^{t\times l},\allowbreak E=E_1+E_2 \varepsilon \in\mathbb{DQ}^{s\times l},\allowbreak F=F_1+F_2 \varepsilon \in\mathbb{DQ}^{p\times n},\allowbreak G=G_1+G_2 \varepsilon \in\mathbb{DQ}^{t\times q},\allowbreak H=H_1+H_2\varepsilon \in\mathbb{DQ}^{p\times q}.\)
Set
\begin{align*}
&\begin{aligned}
&A_{11}=R_{A_1}A_2L_{A_1},
B_{11}=R_{A_1}(B_2-A_2A_1^\dagger B_1),
A_{22}=C_1L_{A_1}L_{A_{11}},\\
&E_{11}=E_1-C_1A_1^\dagger B_1D_1
-C_1L_{A_1}A_{11}^\dagger B_{11}D_1,\\
&E_{22}=A_1^\dagger B_1+L_{A_1}A_{11}^\dagger B_{11}
+L_{A_1}L_{A_{11}}A_{22}^\dagger E_{11}D_1^\dagger,\\
&E_3=E_2-C_1E_{22}D_2-C_2E_{22}D_1
-C_1A_1^\dagger B_2D_1+C_1A_1^\dagger A_2E_{22}D_1,\\
&M_{00}=(C_2-C_1A_1^\dagger A_2)L_{A_1}L_{A_{11}}L_{A_{22}},
M_{11}=C_1L_{A_1},\\
&N_1=R_{D_1}D_2,N_{11}=N_1L_{D_1},
M_{22}=R_{M_{11}}M_{00},\\
&K_1=E_{22}+M_{22}^{\dagger}E_3D_1^{\dagger}+A_{22}^{\dagger}E_3N_{11}^{\dagger},\\
&K_2=A_1^\dagger B_2+\bigl(M_{11}^\dagger-M_{11}^\dagger M_{00}M_{22}^\dagger\bigr)
E_3D_1^\dagger-M_{11}^\dagger E_3N_{11}^\dagger N_1D_1^\dagger,
\end{aligned}
\tag{3.1}\label{3.1}\\[3mm]
&\begin{aligned}
&Q_1=L_{A_1}L_{A_{11}}L_{A_{22}}L_{M_{22}},
Q_2=L_{A_1}L_{A_{11}}L_{A_{22}},
Q_3=L_{A_1}L_{A_{11}},\\
&P_1=F_1Q_1,P_2=F_1Q_2,P_3=F_1Q_3,
P_4=R_{D_1}G_1,P_5=R_{N_{11}}P_4,
P_6=R_{P_2}P_3,\\
&P_7=R_{P_1}P_2,
H_3=H_1-F_1K_1G_1,
V_3^{(0)}=P_6^\dagger H_3P_5^\dagger,
V_2^{(0)}=P_7^\dagger \bigl(H_3-P_3V_3^{(0)}P_5\bigr)P_4^\dagger,\\
&V_1^{(0)}=P_1^\dagger \bigl(H_3-P_2V_2^{(0)}P_4 -P_3V_3^{(0)}P_5\bigr)G_1^\dagger,
X_1^{(0)}=K_1+V_1^{(0)}+V_2^{(0)}+V_3^{(0)},\\
&X_2^{(0)}=K_2-A_1^\dagger A_2X_1^{(0)}
-M_{11}^\dagger M_{00}L_{M_{22}}V_1^{(0)}D_1D_1^\dagger
-M_{11}^\dagger A_{22}V_3^{(0)}R_{N_{11}}N_1D_1^\dagger,\\
&\widehat P_1=Q_1L_{P_1},
\widehat P_2=(Q_2-P_1^\dagger P_2)L_{P_7},
\widehat P_3=P_1^\dagger-P_1^\dagger P_2P_7^\dagger,
\widehat P_5=R_{N_{11}}R_{D_1},\\
&\widehat P_4=\bigl[Q_3-(\widehat P_3+P_7^\dagger)P_3\bigr]L_{P_6},
\widehat Q_1=R_{G_1},
\widehat Q_2=R_{D_1}R_{P_4},
\widehat Q_3=\widehat P_5 R_{P_5},
\end{aligned}
\tag{3.2}\label{3.2}\\[3mm]
&\begin{aligned}
&F_{00}=F_2-F_1A_1^\dagger A_2,
F_{11}=F_1L_{A_1},
F_{22}=F_{11}L_{M_{11}},
F_{33}=R_{F_{22}}F_{11},\\
&H_4=H_2-F_1X_1^{(0)}G_2-\bigl(F_1X_2^{(0)}+F_2X_1^{(0)}\bigr)G_1,
\widehat C_1=R_{F_{11}}F_{00}\widehat P_1,\\
&\widehat C_2=R_{F_{11}}F_{00}\widehat P_2,
\widehat C_3=R_{F_{11}}F_{00}\widehat P_4,
\widehat D_i=\widehat Q_iG_2L_{G_1}(i=1,2,3),\\
&\widehat E_{11}=R_{F_{11}}H_4,
\widehat E_{22}=H_4L_{G_1},
\widehat E_{33}=R_{F_{22}}H_4L_{P_4},\\
&\widehat A_{11}=R_{F_{22}}\bigl[F_{00}
-F_1M_{11}^\dagger(C_2-C_1A_1^\dagger A_2)\bigr]\widehat P_1,
\widehat A_{22}=R_{F_{22}}P_3,\\
&\widehat A_{33}=\widehat A_{11}L_{\widehat C_1},
\widehat B_{11}=G_1L_{P_4},
\widehat B_{22}=\widehat Q_3(G_2-D_2D_1^\dagger G_1)L_{P_4},\\
&\widehat B_{33}=R_{\widehat D_3}\widehat B_{22},
U_5^{(0)}=\widehat C_1^\dagger\widehat E_{11} L_{P_4}\widehat B_{11}^\dagger,
U_2^{(0)}=P_6^\dagger R_{P_2}\widehat E_{22}\widehat D_3^\dagger,\\
&\widehat E_{44}=\widehat E_{33} -\widehat A_{11}U_5^{(0)}\widehat B_{11}
-\widehat A_{22}U_2^{(0)}\widehat B_{22},
\widehat M_{11}=R_{\widehat C_2}\widehat C_3,\widehat M_{22}=R_{\widehat A_{33}}\widehat A_{22}. 
\end{aligned}
\tag{3.3}\label{3.3}
\end{align*}
Then the following statements are equivalent:

(1) System \eqref{1.1} is consistent.

(2)
\begin{align*}
\begin{aligned}
R_{A_1}B_1=0,\;
R_{A_{11}}B_{11}=0,\;
E_1L_{D_1}=0,\;
R_{A_{22}}E_{11}=0,&\\
R_{A_{22}}E_3L_{D_1}=0,\;
E_3L_{D_1}L_{N_{11}}=0,\;
R_{M_{22}}R_{M_{11}}E_3=0,&
\end{aligned}
&\tag{3.4}\label{3.4}\\[3mm]
R_{P_3}H_3=0,\;
H_3L_{G_1}=0,\;
R_{P_1}H_3L_{P_4}=0,\;
R_{P_2}H_3L_{P_5}=0.
&\tag{3.5}\label{3.5}\\[3mm]
\begin{aligned}
R_{\widehat C_3}\widehat E_{11}=0,\;
R_{\widehat C_2}\widehat E_{11}L_{P_5}=0,\;
R_{P_3}\widehat E_{22}=0,\;
\widehat E_{22}L_{\widehat D_1}=0,&\\
R_{P_1}\widehat E_{22}L_{\widehat D_2}=0,\;
R_{P_2}\widehat E_{22}L_{\widehat D_3}=0,\;
R_{(\widehat A_{33},\widehat A_{22})}\widehat E_{44}=0,\;
R_{\widehat A_{33}}\widehat E_{44}L_{\widehat B_{33}}=0.&
\end{aligned}
&\tag{3.6}\label{3.6}
\end{align*}

(3)
\begin{align*}
&r(A_1,B_1)=r(A_1).
\tag{R1}\label{R1}
\\[2mm]
&r\begin{pmatrix}0&A_1&B_1\\A_1&A_2&B_2\end{pmatrix}
=r\begin{pmatrix}0&A_1\\A_1&A_2\end{pmatrix}.
\tag{R2}\label{R2}
\\[2mm]
&r\binom{E_1}{D_1}=r(D_1).
\tag{R3}\label{R3}
\\[2mm]
&r\begin{pmatrix}
0&C_1&E_1\\A_1&A_2&B_2D_1\\0&A_1&B_1D_1
\end{pmatrix}
=r\begin{pmatrix}0&A_1\\A_1&A_2\\0&C_1\end{pmatrix}.
\tag{R4}\label{R4}
\\[2mm]
&r\begin{pmatrix}
0&B_1D_2&A_1\\A_1&B_2D_2&A_2\\0&E_2&C_1\\0&D_1&0
\end{pmatrix}
=r\begin{pmatrix}0&A_1\\A_1&A_2\\0&C_1\end{pmatrix}+r(D_1).
\tag{R5}\label{R5}
\\[2mm]
&r\begin{pmatrix}0&D_1\\D_1&D_2\\E_1&E_2\end{pmatrix}
=r\begin{pmatrix}0&D_1\\D_1&D_2\end{pmatrix}.
\tag{R6}\label{R6}
\\[2mm]
&r\begin{pmatrix}
0&A_1&A_2&B_2D_1+B_1D_2\\
0&0&A_1&B_1D_1\\
A_1&0&A_2&B_2D_1\\
0&0&C_1&E_1\\
0&C_1&C_2&E_2
\end{pmatrix}
=r\begin{pmatrix}
0&A_1&A_2\\0&0&A_1\\A_1&0&A_2\\0&0&C_1\\0&C_1&C_2
\end{pmatrix}.
\tag{R7}\label{R7}
\\[2mm]
&r\begin{pmatrix}
0&A_1&B_1G_1\\A_1&A_2&B_2G_1\\0&F_1&H_1
\end{pmatrix}
=r\begin{pmatrix}0&A_1\\A_1&A_2\\0&F_1\end{pmatrix}.
\tag{R8}\label{R8}
\\[2mm]
&r\binom{G_1}{H_1}=r(G_1).
\tag{R9}\label{R9}
\\[2mm]
&r\begin{pmatrix}
B_2D_1+B_1D_2&0&0&A_1&A_2\\
B_1D_1&0&0&0&A_1\\
B_2D_1&0&A_1&0&A_2\\
E_1&0&0&0&C_1\\
E_2&0&0&C_1&C_2\\
0&-H_1&0&0&F_1\\
D_1&G_1&0&0&0 \end{pmatrix}
= r\begin{pmatrix}
0&A_1&A_2\\0&0&A_1\\A_1&0&A_2\\0&0&C_1\\0&C_1&C_2\\0&0&F_1
\end{pmatrix}
+r(D_1,G_1).
\tag{R10}\label{R10}
\\[2mm]
&r\begin{pmatrix}
B_1D_1&B_1D_2&0&0&A_1\\
B_2D_1&B_2D_2&0&A_1&A_2\\
E_1&E_2&0&0&C_1\\
0&0&-H_1&0&F_1\\
D_1&D_2&G_1&0&0\\
0&D_1&0&0&0 \end{pmatrix}
=r\begin{pmatrix} 
0&A_1\\A_1&A_2\\0&C_1\\0&F_1\end{pmatrix}
+r\begin{pmatrix}D_1&D_2&G_1\\0&D_1&0\end{pmatrix}.
\tag{R11}\label{R11}
\\[2mm]
&r\begin{pmatrix}
0&A_1&B_1G_1\\
A_1&A_2&B_2G_1+B_1G_2\\
0&F_1&H_1\\
F_1&F_2&H_2
\end{pmatrix}
=r\begin{pmatrix}0&A_1\\A_1&A_2\\0&F_1\\F_1&F_2\end{pmatrix}.
\tag{R12}\label{R12}
\\[2mm]
&r\begin{pmatrix}
B_1D_1&B_1D_2&0&0&A_1\\
B_2D_1&B_2D_2&-B_1G_2&A_1&A_2\\
E_1&E_2&0&0&C_1\\
0&0&-H_1&0&F_1\\
0&0&-H_2&F_1&F_2\\
D_1&D_2&G_1&0&0\\
0&D_1&0&0&0 \end{pmatrix}
= r\begin{pmatrix}
0&A_1\\A_1&A_2\\0&C_1\\0&F_1\\F_1&F_2
\end{pmatrix}
+r\begin{pmatrix}D_1&D_2&G_1\\0&D_1&0\end{pmatrix}.
\tag{R13}\label{R13}
\\[2mm]
&r\begin{pmatrix}
0&B_1G_2&A_1\\A_1&B_2G_2&A_2\\0&H_2&F_1\\0&G_1&0
\end{pmatrix}
=r\begin{pmatrix}0&A_1\\A_1&A_2\\0&F_1\end{pmatrix}+r(G_1).
\tag{R14}\label{R14}
\\[2mm]
&r\begin{pmatrix}G_1&G_2\\0&G_1\\H_1&H_2\end{pmatrix}
=r\begin{pmatrix}G_1&G_2\\0&G_1\end{pmatrix}.
\tag{R15}\label{R15}
\\[2mm]
&r\begin{pmatrix}
B_2D_1+B_1D_2&0&0&0&A_1&A_2\\
B_1D_1&0&0&0&0&A_1\\
B_2D_1&0&0&A_1&0&A_2\\
E_1&0&0&0&0&C_1\\
E_2&0&0&0&C_1&C_2\\
0&-H_1&-H_2&0&0&F_1\\
D_1&G_1&G_2&0&0&0\\
0&0&G_1&0&0&0 \end{pmatrix}
= r\begin{pmatrix}
0&A_1&A_2\\0&0&A_1\\A_1&0&A_2\\0&0&C_1\\0&C_1&C_2\\0&0&F_1
\end{pmatrix}
+r\begin{pmatrix}D_1&G_1&G_2\\0&0&G_1\end{pmatrix}.
\tag{R16}\label{R16}
\\[2mm]
&r\begin{pmatrix}
B_1D_1&B_1D_2&0&0&0&A_1\\
B_2D_1&B_2D_2&0&0&A_1&A_2\\
E_1&E_2&0&0&0&C_1\\
0&0&-H_1&-H_2&0&F_1\\
D_1&D_2&G_1&G_2&0&0\\
0&D_1&0&0&0&0\\
0&0&0&G_1&0&0 \end{pmatrix}
=r\begin{pmatrix}
0&A_1\\A_1&A_2\\0&C_1\\0&F_1\end{pmatrix}
+r\begin{pmatrix}
D_1&D_2&G_1&G_2\\0&D_1&0&0\\0&0&0&G_1
\end{pmatrix}.\tag{R17}\label{R17}
\\[2mm]
&r\begin{pmatrix}
B_2D_1+B_1D_2&0&A_1&A_2&0&0\\
B_1D_1&0&0&A_1&0&0\\
E_1&0&0&C_1&0&0\\
E_2&0&C_1&C_2&0&0\\
B_1D_2&B_1G_2&0&0&0&A_1\\
B_2D_2&B_2G_2&0&0&A_1&A_2\\
0&-H_1&0&F_1&0&0\\
0&-H_2&F_1&F_2&0&-F_1\\
D_1&G_1&0&0&0&0 \end{pmatrix}
= r\begin{pmatrix}
A_1&A_2&0&0\\0&A_1&0&0\\0&C_1&0&0\\C_1&C_2&0&0\\
0&0&0&A_1\\0&0&A_1&A_2\\0&F_1&0&0\\F_1&F_2&0&-F_1
\end{pmatrix}+r\begin{pmatrix}D_1&G_1\end{pmatrix}.
\tag{R18}\label{R18}
\\[2mm]
&r\begin{pmatrix}
B_1D_1&0&A_1&0&0&0\\
E_1&0&C_1&0&0&0\\
0&-H_1&F_1&0&0&0\\
D_1&G_1&0&0&0&0\\
B_2D_1+B_1D_2&0&A_2&B_1D_1&0&A_1\\
E_2&0&C_2&E_1&0&C_1\\
0&-H_2&F_2&0&-H_1&F_1\\
D_2&G_2&0&D_1&G_1&0 \end{pmatrix}
=r\begin{pmatrix}
A_1&0\\C_1&0\\F_1&0\\A_2&A_1\\C_2&C_1\\F_2&F_1
\end{pmatrix}
+r\begin{pmatrix}
D_1&G_1&0&0\\D_2&G_2&D_1&G_1
\end{pmatrix}.
\tag{R19}\label{R19}
\end{align*}
In this case, the general solution to system \eqref{1.1} can be expressed as follows:
\begin{align*}
\begin{aligned}
X_1={}&K_1+Q_1V_1+Q_2V_2R_{D_1}+Q_3V_3\widehat P_5,\\
X_2={}&K_2-A_1^\dagger A_2X_1
-M_{11}^\dagger M_{00}L_{M_{22}}V_1D_1D_1^\dagger
-M_{11}^\dagger A_{22}V_3R_{N_{11}}N_1D_1^\dagger\\
&+L_{A_1}L_{M_{11}}V_4+L_{A_1}V_5R_{D_1},
\end{aligned}
\tag{3.7}\label{3.7}
\end{align*}
where
\begin{align*}
\begin{aligned}
V_1={}&P_1^\dagger(H_3-P_2V_2P_4-P_3V_3P_5)G_1^\dagger
+L_{P_1}U_5+U_6R_{G_1},\\
V_2={}&P_7^\dagger(H_3-P_3V_3P_5)P_4^\dagger
+L_{P_7}U_3+U_4R_{P_4},\\
V_3={}&P_6^\dagger H_3P_5^\dagger
+L_{P_6}U_1+U_2R_{P_5},\\
V_4={}&F_{22}^\dagger(\widehat E_3-F_{11}V_5P_4)G_1^\dagger
+L_{F_{22}}\Gamma_{16}+\Gamma_{17}R_{G_1},\\
V_5={}&F_{33}^\dagger\widehat E_3P_4^\dagger
+L_{F_{33}}\Gamma_{14}+\Gamma_{15}R_{P_4},\\
\widehat E_3={}&H_2-F_1K_2G_1-F_1X_1G_2-F_{00}X_1G_1
+F_1M_{11}^\dagger M_{00}L_{M_{22}}V_1D_1D_1^\dagger G_1\\
&+F_1M_{11}^\dagger A_{22}V_3R_{N_{11}}N_1D_1^\dagger G_1.
\end{aligned}
\tag{3.8}\label{3.8}
\end{align*}
and
\begin{align*}
\begin{aligned}
U_1={}&\widehat M_{11}^\dagger\widehat E_{11}P_5^\dagger
+L_{\widehat M_{11}}\Gamma_6+\Gamma_7R_{P_5},\\
U_2={}&U_2^{(0)}
+\widehat M_{22}^\dagger\widehat E_{44}\widehat B_{33}^\dagger
+L_{P_6}\Gamma_1+L_{\widehat M_{22}}\Gamma_2R_{\widehat D_3}
+\Gamma_3R_{\widehat B_{33}}R_{\widehat D_3},\\
U_3={}&\widehat C_2^\dagger\bigl(\widehat E_{11}
-\widehat C_1U_5G_1-\widehat C_3U_1P
_5\bigr)P_4^\dagger
+L_{\widehat C_2}\Gamma_8+\Gamma_9R_{P_4},\\
U_4={}&P_7^\dagger
\bigl(\widehat E_{22}-P_3U_2\widehat D_3\bigr)\widehat D_2^\dagger
+L_{P_7}\Gamma_{10}+\Gamma_{11}R_{\widehat D_2}-P_7^\dagger P_3L_{P_6}U_1\widehat P_5,\\
U_5={}&U_5^{(0)}
+\widehat A_{33}^\dagger\bigl[\widehat E_{44}-\widehat A_{22}(U_2-U_2^{(0)})\widehat B_{22}\bigr]
\widehat B_{11}^\dagger+L_{\widehat C_1}L_{\widehat A_{33}}\Gamma_4+\Gamma_5R_{\widehat B_{11}},\\
U_6={}&P_1^\dagger
\Bigl[\widehat E_{22}-P_3U_2\widehat D_3
-P_2\bigl(U_4+P_7^\dagger P_3L_{P_6}U_1\widehat P_5\bigr)\widehat D_2\Bigr]
\widehat D_1^\dagger
+L_{P_1}\Gamma_{12}+\Gamma_{13}R_{\widehat D_1}\\
&-P_1^\dagger P_2L_{P_7}U_3R_{D_1}-\widehat P_3P_3L_{P_6}U_1\widehat P_5.
\end{aligned}
\tag{3.9}\label{3.9}
\end{align*}
where \(\Gamma_i\in\mathbb H^{n\times t}(i=1,\allowbreak \ldots,\allowbreak 17)\) are arbitrary matrices over \(\mathbb{H}\) of appropriate sizes.

\par\noindent\textit{Proof.} Suppose that the system of dual quaternion matrix equations \eqref{1.1} has a solution \(X \in  {\mathbb{{DQ}}}^{n \times  t}\), which can be written as
\begin{align*}
X = {X}_{1} + {X}_{2}\epsilon,
\tag{3.10}\label{3.10}
\end{align*}
Substituting \eqref{3.10} into \eqref{1.1} and equating the standard and infinitesimal parts shows that system \eqref{1.1} is equivalent to the following system of quaternion matrix equations:
\begin{align*}
\begin{cases}
A_1X_1=B_1,\\
A_1X_2+A_2X_1=B_2,\\
C_1X_1D_1=E_1,\\
C_1X_1D_2+C_1X_2D_1+C_2X_1D_1=E_2,\\
F_1X_1G_1=H_1,\\
F_1X_1G_2+F_1X_2G_1+F_2X_1G_1=H_2.
\end{cases}
\tag{3.11}\label{3.11}
\end{align*}
We first establish \((1) \Leftrightarrow  \left( 2\right)\) and derive the general solution to \eqref{3.11}. We then prove \((2) \Leftrightarrow  \left( 3\right)\).

\((1) \Leftrightarrow  \left( 2\right)\): We divide system \eqref{3.11} into three parts:
\begin{align*}
\begin{cases}
A_1X_1=B_1,\\
A_1X_2+A_2X_1=B_2,\\
C_1X_1D_1=E_1,\\
C_1X_1D_2+C_1X_2D_1+C_2X_1D_1=E_2,\\
\end{cases}
\tag{3.12}\label{3.12}
\end{align*}
\begin{align*}
F_1X_1G_1=H_1,
\tag{3.13}\label{3.13}
\end{align*}
and
\begin{align*}
F_1X_1G_2+F_1X_2G_1+F_2X_1G_1=H_2.
\tag{3.14}\label{3.14}
\end{align*}

By Lemma~\ref{Lemma 2.2}, system \eqref{3.12} is consistent if and only if
\begin{gather*}
R_{A_1}B_1=0, R_{A_{11}}B_{11}=0,
E_1L_{D_1}=0, R_{A_{22}}E_{11}=0,\\
R_{A_{22}}E_3L_{D_1}=0,
E_3L_{D_1}L_{N_{11}}=0,
R_{M_{22}} R_{M_{11}}E_3=0,
\end{gather*}
where \({A}_{11},\allowbreak {B}_{11},\allowbreak {A}_{22},\allowbreak {E}_{11},\allowbreak {E}_{3},\allowbreak {N}_{11},\allowbreak M_{11},\allowbreak M_{22},\allowbreak K_{1},\allowbreak K_{2}\) are defined in \eqref{3.1}. These conditions are precisely \eqref{3.4}. In this case, the general solution to \eqref{3.12} is given by
\begin{align*}
\begin{aligned}
X_1={}&K_1+L_{A_1}L_{A_{11}}L_{A_{22}}L_{M_{22}}V_1
+L_{A_1}L_{A_{11}}L_{A_{22}}V_2R_{D_1}+L_{A_1}L_{A_{11}}V_3R_{N_{11}}R_{D_1},\\
X_2={}&K_2-A_1^\dagger A_2X_1-M_{11}^\dagger M_{00}L_{M_{22}}V_1D_1D_1^\dagger
-M_{11}^\dagger A_{22}V_3R_{N_{11}}N_1D_1^\dagger+L_{A_1}L_{M_{11}}V_4+L_{A_1}V_5R_{D_1}.
\end{aligned}
\tag{3.15}\label{3.15}
\end{align*}
where \(V_1,\allowbreak V_2,\allowbreak V_3,\allowbreak V_4,\allowbreak V_5\) are arbitrary matrices over \(\mathbb{H}\) of appropriate sizes. Substituting \eqref{3.15} into \eqref{3.13} yields
\begin{align*}
\begin{aligned}
P_1V_1G_1+P_2V_2P_4+P_3V_3P_5=H_3
\end{aligned}
\tag{3.16}\label{3.16}
\end{align*}
where \(P_1,\allowbreak P_2,\allowbreak P_3,\allowbreak P_4,\allowbreak P_5,\allowbreak H_3\) are defined in \eqref{3.2}. Applying Lemma~\ref{Lemma 2.3} to \eqref{3.16}, we conclude that equation \eqref{3.16} is consistent if and only if
\begin{align*}
R_{P_3}H_3=0, H_3L_{G_1}=0, R_{P_1}H_3L_{P_4}=0, R_{P_2}H_3L_{P_5}=0.
\end{align*}
which is precisely \eqref{3.5}. In this case, the general solution to \eqref{3.16} can be expressed as follows:
\begin{align*}
\begin{aligned} 
V_3={}&P_6^\dagger H_3P_5^\dagger +L_{P_6}U_1+U_2R_{P_5},\\
V_2={}& \bigl(P_7^\dagger-P_7^\dagger P_3P_6^\dagger\bigr) H_3P_4^\dagger-P_7^\dagger P_3L_{P_6}U_1P_5P_4^\dagger +L_{P_7}U_3+U_4R_{P_4},\\
V_1={}& \bigl(P_1^\dagger-P_1^\dagger P_2P_7^\dagger\bigr) \bigl(H_3-P_3P_6^\dagger H_3 -P_3L_{P_6}U_1P_5\bigr)G_1^\dagger
-P_1^\dagger P_2L_{P_7}U_3P_4G_1^\dagger +L_{P_1}U_5+U_6R_{G_1}. \end{aligned}
\tag{3.17}\label{3.17}
\end{align*}
where \(U_1,\allowbreak U_2,\allowbreak U_3.U_4,\allowbreak U_5,\allowbreak U_6\) are arbitrary matrices over \(\mathbb{H}\) of appropriate sizes. Substituting \eqref{3.17} into \eqref{3.15} gives
\begin{align*}
\begin{aligned}
X_1-X_1^{(0)}={}&\widehat P_1U_5
+\widehat P_2U_3R_{D_1}
+\widehat P_4U_1\widehat P_5
+Q_1\Bigl(U_6+P_1^\dagger P_2L_{P_7}U_3R_{D_1}
+\widehat P_3P_3L_{P_6}U_1\widehat P_5\Bigr)\widehat Q_1\\
&+Q_2\Bigl(U_4+P_7^\dagger P_3L_{P_6}U_1\widehat P_5\Bigr)\widehat Q_2
+Q_3U_2\widehat Q_3,\\
X_2-X_2^{(0)}
={}&\bigl(-A_1^\dagger A_2\bigr)
\bigl(X_1-X_1^{(0)}\bigr)
+\bigl(
M_{11}^\dagger C_1A_1^\dagger A_2
-M_{11}^\dagger C_2
\bigr)
\bigl(X_1-X_1^{(0)}\bigr)D_1D_1^\dagger\\
&+\bigl(-M_{11}^\dagger C_1\bigr)
\bigl(X_1-X_1^{(0)}\bigr)D_2D_1^\dagger
+L_{A_1}L_{M_{11}}V_4
+L_{A_1}V_5R_{D_1}.
\end{aligned}
\tag{3.18}\label{3.18}
\end{align*}
where \(Q_i,\allowbreak \widehat Q_i(i=1,\allowbreak 2,\allowbreak 3),\allowbreak \widehat P_j(j=1,\allowbreak 2,\allowbreak 3,\allowbreak 4,\allowbreak 5),\allowbreak X_1^{(0)},\allowbreak X_2^{(0)}\) are defined in \eqref{3.2}. In \eqref{3.2}, \(V_1^{(0)},\allowbreak V_2^{(0)},\allowbreak V_3^{(0)}\) and \(X_1^{(0)},\allowbreak X_2^{(0)}\) denote a particular solution of \eqref{3.16} and a common particular solution to \(\eqref{3.12},\allowbreak \eqref{3.13}\), respectively. Writing \(\Delta X_1=X_1-X_1^{(0)}\) and substituting \eqref{3.18} into \eqref{3.14}, we obtain
\begin{align*}
F_{22}V_4G_1+F_{11}V_5P_4=\widehat E_3,
\tag{3.19}\label{3.19}
\end{align*}
where
\begin{align*}
\begin{aligned}
\widehat E_3={}&H_4-F_1\Delta X_1G_2-F_{00}\Delta X_1G_1
+F_1M_{11}^\dagger
\bigl[C_1\Delta X_1D_2
+(C_2-C_1A_1^\dagger A_2)\Delta X_1D_1\bigr]D_1^\dagger G_1.
\end{aligned}
\tag{3.20}\label{3.20}
\end{align*}
By Lemma~\ref{Lemma 2.4}, equation \eqref{3.19} is consistent if and only if
\begin{align*}
R_{F_{11}}\widehat E_3=0,
\widehat E_3L_{G_1}=0,
R_{F_{22}}\widehat E_3L_{P_4}=0.
\tag{3.21}\label{3.21}
\end{align*}
In this case, the general solution to \eqref{3.19} for \(V_4,\allowbreak V_5\) is given by
\begin{align*}
\begin{aligned}
V_5={}&F_{33}^\dagger\widehat E_3P_4^\dagger
+L_{F_{33}}\Gamma_{14}+\Gamma_{15}R_{P_4},\\
V_4={}&F_{22}^\dagger
\bigl(\widehat E_3-F_{11}V_5P_4\bigr)G_1^\dagger
+L_{F_{22}}\Gamma_{16}+\Gamma_{17}R_{G_1}.
\end{aligned}
\tag{3.22}\label{3.22}
\end{align*}
where \(\Gamma_{14},\allowbreak \Gamma_{15},\allowbreak \Gamma_{16},\allowbreak \Gamma_{17}\) are arbitrary matrices over \(\mathbb{H}\) of appropriate sizes. The conditions in \eqref{3.21} are equivalent, respectively, to
\begin{align*}
\widehat C_1U_5G_1+\widehat C_2U_3P_4+\widehat C_3U_1P_5=\widehat E_{11},
\tag{3.23}\label{3.23}&\\
P_1\Bigl(U_6+P_1^\dagger P_2L_{P_7}U_3R_{D_1}
+\widehat P_3P_3L_{P_6}U_1\widehat P_5\Bigr)\widehat D_1
+P_2\Bigl(U_4+P_7^\dagger P_3L_{P_6}U_1\widehat P_5\Bigr)\widehat D_2
+P_3U_2\widehat D_3=\widehat E_{22},
\tag{3.24}\label{3.24}&\\
\widehat A_{11}U_5\widehat B_{11}+\widehat A_{22}U_2\widehat B_{22}=\widehat E_{33}.
\tag{3.25}\label{3.25}&
\end{align*}
where \(\widehat C_i,\allowbreak \widehat D_i,\allowbreak \widehat E_{ii}(i=1,\allowbreak 2,\allowbreak 3),\allowbreak \widehat A_{11},\allowbreak \widehat A_{22},\allowbreak \widehat B_{11},\allowbreak \widehat B_{22}\) are defined in \eqref{3.3}. Thus, determining parameter values for which equation \eqref{3.19} is consistent reduces to finding a common solution to \(\eqref{3.23},\allowbreak \eqref{3.24},\allowbreak \eqref{3.25}\).

Since \(\widehat C_i,\allowbreak P_i,\allowbreak \widehat D_i(i=1,\allowbreak 2,\allowbreak 3)\) satisfy the hypotheses of Lemma~\ref{Lemma 2.3}, equation \eqref{3.23} is solvable for \(U_1,\allowbreak U_3,\allowbreak U_5\) if and only if
\begin{align*}
\begin{gathered} 
R_{\widehat C_3}\widehat E_{11}=0, \widehat E_{11}L_{G_1}=0,
R_{\widehat C_1}\widehat E_{11}L_{P_4}=0, R_{\widehat C_2}\widehat E_{11}L_{P_5}=0.
\end{gathered} 
\tag{3.26}\label{3.26}
\end{align*}
Once \(U_1,\allowbreak U_3\) have been fixed, Lemma~\ref{Lemma 2.3} implies that equation \eqref{3.24} is solvable for \(U_2,\allowbreak U_4,\allowbreak U_6\) if and only if
\begin{align*}
\begin{gathered} 
R_{P_3}\widehat E_{22}=0,\widehat E_{22}L_{\widehat D_1}=0,
R_{P_1}\widehat E_{22}L_{\widehat D_2}=0, R_{P_2}\widehat E_{22}L_{\widehat D_3}=0.
\end{gathered} 
\tag{3.27}\label{3.27}
\end{align*}
However, \(\eqref{3.26},\allowbreak \eqref{3.27}\) guarantee only the separate consistency of \eqref{3.23} and \eqref{3.24}. To satisfy \eqref{3.25} simultaneously, we must determine the admissible values of \(U_5,\allowbreak U_2\).

First, fix \(U_5\) and rewrite \eqref{3.23} as
\begin{align*}
\widehat C_2U_3P_4+\widehat C_3U_1P_5 =\widehat E_{11}-\widehat C_1U_5G_1.
\end{align*}
By Lemma~\ref{Lemma 2.4}, this equation is solvable for \(U_1,\allowbreak U_3\) if and only if
\begin{align*}
R_{\widehat C_3}\widehat E_{11}=0,
R_{\widehat C_2}\widehat E_{11}L_{P_5}=0,
\widehat C_1U_5\widehat B_{11} =\widehat E_{11}L_{P_4}.
\end{align*}
In this case, the general solution to \eqref{3.23} for \(U_1,\allowbreak U_3\) is given by
\begin{align*}
\begin{aligned}
U_1={}&\widehat M_{11}^\dagger\widehat E_{11}P_5^\dagger
+L_{\widehat M_{11}}\Gamma_6+\Gamma_7R_{P_5},\\
U_3={}&\widehat C_2^\dagger
\bigl(\widehat E_{11}-\widehat C_1U_5G_1-\widehat C_3U_1P_5\bigr)P_4^\dagger
+L_{\widehat C_2}\Gamma_8+\Gamma_9R_{P_4}.
\end{aligned}
\tag{3.28}\label{3.28}
\end{align*}
where \(\Gamma_6,\allowbreak \Gamma_7,\allowbreak \Gamma_8,\allowbreak \Gamma_9\) are arbitrary matrices over \(\mathbb{H}\) of appropriate sizes. For the equation \(\widehat C_1U_5\widehat B_{11} =\widehat E_{11}L_{P_4}\), Lemma~\ref{Lemma 2.1} gives the consistency conditions
\begin{align*}
R_{\widehat C_1}\widehat E_{11}L_{P_4}=0,\widehat E_{11}L_{G_1}=0
\end{align*}
both of which are included in \eqref{3.26}. In this case, the general solution to the equation \(\widehat C_1U_5\widehat B_{11} =\widehat E_{11}L_{P_4}\) is given by
\begin{align*}
\begin{aligned} 
U_5=U_5^{(0)} +L_{\widehat C_1}Y+JR_{\widehat B_{11}},
\end{aligned} 
\tag{3.29}\label{3.29}
\end{align*}
where \(U_5^{(0)}\) is defined in \eqref{3.3}, and \(Y,\allowbreak  J\) are arbitrary matrices over \(\mathbb{H}\) of appropriate sizes. Next, fix \(U_2\) and suppose that \(U_1,\allowbreak U_3\) have already been determined. Rewrite \eqref{3.24} as
\begin{align*}
\begin{aligned}
P_1\Bigl(U_6+P_1^\dagger P_2L_{P_7}U_3R_{D_1}
+\widehat P_3P_3L_{P_6}U_1\widehat P_5\Bigr)\widehat D_1
+P_2\Bigl(U_4+P_7^\dagger P_3L_{P_6}U_1\widehat P_5\Bigr)\widehat D_2
=\widehat E_{22}-P_3U_2\widehat D_3.
\end{aligned}
\end{align*}
By Lemma~\ref{Lemma 2.4}, this equation is solvable for \(U_4,\allowbreak U_6\) if and only if
\begin{align*}
\widehat E_{22}L_{\widehat D_1}=0,
R_{P_1}\widehat E_{22}L_{\widehat D_2}=0,
P_6U_2\widehat D_3=R_{P_2}\widehat E_{22}.
\end{align*}
In this case, the general solution to \eqref{3.24} for \(U_4,\allowbreak U_6\) is given by
\begin{align*}
\begin{aligned}
U_4={}&P_7^\dagger
\bigl(\widehat E_{22}-P_3U_2\widehat D_3\bigr)\widehat D_2^\dagger
+L_{P_7}\Gamma_{10}+\Gamma_{11}R_{\widehat D_2}
-P_7^\dagger P_3L_{P_6}U_1\widehat P_5,\\
U_6={}&P_1^\dagger
\Bigl[\widehat E_{22}-P_3U_2\widehat D_3
-P_2\bigl(U_4+P_7^\dagger P_3L_{P_6}U_1\widehat P_5\bigr)\widehat D_2\Bigr]
\widehat D_1^\dagger\\
&+L_{P_1}\Gamma_{12}+\Gamma_{13}R_{\widehat D_1}
-P_1^\dagger P_2L_{P_7}U_3R_{D_1}
-\widehat P_3P_3L_{P_6}U_1\widehat P_5.
\end{aligned}
\tag{3.30}\label{3.30}
\end{align*}
where \(\Gamma_{10},\allowbreak \Gamma_{11},\allowbreak \Gamma_{12},\allowbreak \Gamma_{13}\) are arbitrary matrices over \(\mathbb{H}\) of appropriate sizes. For the equation \(P_6U_2\widehat D_3=R_{P_2}\widehat E_{22}\), Lemma~\ref{Lemma 2.1} gives the consistency conditions
\begin{align*}
R_{P_3}\widehat E_{22}=0,,R_{P_2}\widehat E_{22}L_{\widehat D_3}=0.
\end{align*}
both of which are included in \eqref{3.27}. In this case, the general solution to the equation \(P_6U_2\widehat D_3=R_{P_2}\widehat E_{22}\) is given by
\begin{align*}
\begin{aligned} 
U_2=U_2^{(0)} +L_{P_6}\Gamma_1+ZR_{\widehat D_3}, 
\end{aligned} 
\tag{3.31}\label{3.31}
\end{align*}
where \(U_2^{(0)}\) is defined in \eqref{3.3}, and \(Z,\allowbreak  \Gamma_1\) are arbitrary matrices over \(\mathbb{H}\) of appropriate sizes.

Therefore, under \(\eqref{3.26},\allowbreak \eqref{3.27}\), substituting \(\eqref{3.29},\allowbreak \eqref{3.31}\) into \eqref{3.25} gives
\begin{align*}
\begin{aligned} 
\widehat A_{33}Y\widehat B_{11} +\widehat A_{22}Z\widehat B_{33} =\widehat E_{44}. 
\end{aligned} 
\tag{3.32}\label{3.32}
\end{align*}
where \(\widehat A_{33},\allowbreak \widehat B_{33},\allowbreak \widehat E_{44}\) are defined in \eqref{3.3}. By Lemma~\ref{Lemma 2.4}, equation \eqref{3.32} is consistent if and only if

\begin{align*}
\begin{gathered}
R_{(\widehat A_{33},\widehat A_{22})}\widehat E_{44}=0,
\widehat E_{44}L_{\widehat B_{11}}=0,
R_{\widehat A_{33}}\widehat E_{44}L_{\widehat B_{33}}=0.
\end{gathered}
\tag{3.33}\label{3.33}
\end{align*}

In this case, the general solution to \eqref{3.32} is given by
\begin{align*}
\begin{aligned}
Z={}&\widehat M_{22}^\dagger\widehat E_{44}\widehat B_{33}^\dagger
+L_{\widehat M_{22}}\Gamma_2+\Gamma_3R_{\widehat B_{33}},\\
Y={}&\widehat A_{33}^\dagger
\bigl(\widehat E_{44}-\widehat A_{22}Z\widehat B_{33}\bigr)
\widehat B_{11}^\dagger
+L_{\widehat A_{33}}\Gamma_4+K R_{\widehat B_{11}}.
\end{aligned}
\tag{3.34}\label{3.34}
\end{align*}
where \(\Gamma_2,\allowbreak \Gamma_3,\allowbreak \Gamma_4,\allowbreak K\) are arbitrary matrices over \(\mathbb{H}\) of appropriate sizes.

The definitions yield the following implications: \(R_{P_3}\widehat E_{22}=0\) implies \(\widehat E_{11}L_{G_1} =0\); \(R_{(\widehat A_{33},\allowbreak \widehat A_{22})}\widehat E_{44}=0\) implies \(R_{\widehat C_1}\widehat E_{11}L_{P_4}=0\); and \(R_{P_3}\widehat E_{22}=0,\allowbreak R_{P_2}\widehat E_{22}L_{\widehat D_3}=0\) imply \(\widehat E_{44}L_{\widehat B_{11}} =0\).

Thus, the existence of parameter values satisfying \eqref{3.21}, equivalently a common solution to \(\eqref{3.23},\allowbreak \eqref{3.24},\allowbreak \eqref{3.25}\), is equivalent to the simultaneous validity of \(\eqref{3.26},\allowbreak \eqref{3.27}\) and \eqref{3.33}. Using the preceding implications, we conclude that equation \eqref{3.19} is consistent for some parameter values if and only if
\begin{align*}
R_{\widehat C_3}\widehat E_{11}=0,\;R_{\widehat C_2}\widehat E_{11}L_{P_5}=0,\;
R_{P_3}\widehat E_{22}=0,\; \widehat E_{22}L_{\widehat D_1}=0,&\\
R_{P_1}\widehat E_{22}L_{\widehat D_2}=0,\; R_{P_2}\widehat E_{22}L_{\widehat D_3}=0,\;
R_{(\widehat A_{33},\widehat A_{22})}\widehat E_{44}=0,\; 
R_{\widehat A_{33}}\widehat E_{44}L_{\widehat B_{33}}=0.&
\end{align*}
which is precisely \eqref{3.6}. Since \(J,\allowbreak K\in\mathbb H^{n\times t}\) are independently arbitrary, setting \(\Gamma_5=L_{\widehat C_1}K+J,\allowbreak \) leaves \(\Gamma_5\in\mathbb H^{n\times t}\) arbitrary. Substituting \eqref{3.34} into \eqref{3.29} and \eqref{3.31} gives
\begin{align*}
\begin{aligned}
U_2={}&U_2^{(0)}
+\widehat M_{22}^\dagger\widehat E_{44}\widehat B_{33}^\dagger
+L_{P_6}\Gamma_1
+L_{\widehat M_{22}}\Gamma_2R_{\widehat D_3}
+\Gamma_3R_{\widehat B_{33}}R_{\widehat D_3},\\
U_5={}&U_5^{(0)}
+\widehat A_{33}^\dagger
\bigl[\widehat E_{44}-\widehat A_{22}(U_2-U_2^{(0)})\widehat B_{22}\bigr]
\widehat B_{11}^\dagger
+L_{\widehat C_1}L_{\widehat A_{33}}\Gamma_4
+\Gamma_5R_{\widehat B_{11}}.
\end{aligned}
\tag{3.35}\label{3.35}
\end{align*}
Consequently, system \eqref{3.11} is consistent if and only if \(\eqref{3.4},\allowbreak \eqref{3.5},\allowbreak \eqref{3.6}\) hold simultaneously. In this case, the general solution to system \eqref{3.11} can be obtained as follows.

First, substitute \eqref{3.35} into \eqref{3.28} to obtain \(U_1,\allowbreak U_3\), and then use \eqref{3.30} to determine \(U_4,\allowbreak U_6\). Once \(U_i(i=1,\allowbreak \ldots,\allowbreak 6)\) have been determined, substitute them into \eqref{3.17} and \eqref{3.18} to obtain \(V_1,\allowbreak V_2,\allowbreak V_3\) and \(X_1\), respectively. Substituting \(X_1\)into \eqref{3.20} gives \(\widehat E_3\); then \eqref{3.22} determines \(V_4,\allowbreak V_5\). Finally, \eqref{3.15} gives \(X_2\). This establishes the equivalence of (1) and (2) and yields the general solution, expressed by \(\eqref{3.7},\allowbreak \eqref{3.8},\allowbreak \eqref{3.9}\), to system \eqref{3.11}. We next prove \(\left( 2\right)  \Leftrightarrow  \left( 3\right)\).

\(\left( 2\right)  \Leftrightarrow  \left( 3\right)\): We again divide the proof into three parts.

First, Lemma~\ref{Lemma 2.2} shows that \eqref{3.4} holds if and only if \((Ri)(i=1,\allowbreak \ldots,\allowbreak 7)\) hold. In this case,
\begin{align*}
X_1=K_1,X_2=K_2-A_1^\dagger A_2K_1
\end{align*}
is a particular solution to \eqref{3.12}. Noting that \(H_3=H_1-F_1K_1G_1\), we next establish \(\eqref{3.5} \Leftrightarrow \eqref{R8},\allowbreak \eqref{R9},\allowbreak \eqref{R10},\allowbreak \eqref{R11}\).By Lemma~\ref{Lemma 2.5} and elementary block transformations, we obtain
\begingroup
\begin{align*}
R_{P_3}H_3=0
&\Longleftrightarrow r(R_{P_3}H_3)=0
\Longleftrightarrow
r\begin{pmatrix}P_3&H_3\end{pmatrix}=r(P_3)\\
&\Longleftrightarrow
r\begin{pmatrix}F_1L_{A_1}L_{A_{11}}&H_3\end{pmatrix}=r(F_1L_{A_1}L_{A_{11}})\\
&\Longleftrightarrow
r\begin{pmatrix}F_1L_{A_1}&H_3\\A_{11}&0\end{pmatrix}
=r\begin{pmatrix}F_1L_{A_1}\\A_{11}\end{pmatrix}\\
&\Longleftrightarrow
r\begin{pmatrix}F_1&H_3\\R_{A_1}A_2&0\\A_1&0\end{pmatrix}
=r\begin{pmatrix}F_1\\R_{A_1}A_2\\A_1\end{pmatrix}\\
&\Longleftrightarrow
r\begin{pmatrix}0&A_1&0\\A_1&A_2&0\\0&F_1&H_3\end{pmatrix}
=r\begin{pmatrix}0&A_1\\A_1&A_2\\0&F_1\end{pmatrix}\\
&\Longleftrightarrow
r\begin{pmatrix}0&A_1&B_1G_1\\A_1&A_2&B_2G_1\\0&F_1&H_1\end{pmatrix}
=r\begin{pmatrix}0&A_1\\A_1&A_2\\0&F_1\end{pmatrix}.\\
H_3L_{G_1}=0
&\Longleftrightarrow 
r(H_3L_{G_1})=0
\Longleftrightarrow 
r\begin{pmatrix}G_1\\H_3\end{pmatrix}=r(G_1)\\
&\Longleftrightarrow 
r\binom{G_1}{H_1}=r(G_1).\\
R_{P_1}H_3L_{P_4}=0
&\Longleftrightarrow
r(R_{P_1}H_3L_{P_4})=0
\Longleftrightarrow
r\begin{pmatrix}H_3&P_1\\P_4&0\end{pmatrix}
=r(P_1)+r(P_4)\\
&\Longleftrightarrow 
r\begin{pmatrix}H_3&F_1Q_1\\R_{D_1}G_1&0\end{pmatrix}
=r(F_1Q_1)+r(R_{D_1}G_1)\\
&\Longleftrightarrow 
r\begin{pmatrix}0&-H_3&F_1Q_1\\D_1&G_1&0\end{pmatrix}
=r(F_1Q_1)+r\begin{pmatrix}D_1&G_1\end{pmatrix}\\
&\Longleftrightarrow 
r\begin{pmatrix}0&-H_3&F_1Q_3 L_{A_{22}}\\D_1&G_1&0\\0&0&M_{22}\end{pmatrix}
=r\begin{pmatrix}F_1Q_3 L_{A_{22}}\\M_{22}\end{pmatrix}
+r\begin{pmatrix}D_1&G_1\end{pmatrix}\\
&\Longleftrightarrow 
r\begin{pmatrix}
0&-H_3&F_1\\D_1&G_1&0\\0&0&M_{22}\\0&0&C_1\\
0&0&R_{A_1}A_2\\0&0&A_1\end{pmatrix}
 =r\begin{pmatrix}
F_1\\M_{22}\\C_1\\R_{A_1}A_2\\A_1\end{pmatrix}
+r\begin{pmatrix}D_1&G_1\end{pmatrix}\\
&\Longleftrightarrow 
r\begin{pmatrix}
0&0&0&A_1&A_2\\0&0&0&0&A_1\\0&0&A_1&0&A_2\\0&0&0&0&C_1\\
0&0&0&C_1&C_2\\0&-H_3&0&0&F_1\\D_1&G_1&0&0&0\end{pmatrix}
=r\begin{pmatrix}
0&A_1&A_2\\0&0&A_1\\A_1&0&A_2\\0&0&C_1\\0&C_1&C_2\\0&0&F_1\end{pmatrix}+r\begin{pmatrix}D_1&G_1\end{pmatrix}\\
&\Longleftrightarrow
r\begin{pmatrix}
B_2D_1+B_1D_2&0&0&A_1&A_2\\B_1D_1&0&0&0&A_1\\B_2D_1&0&A_1&0&A_2\\
E_1&0&0&0&C_1\\E_2&0&0&C_1&C_2\\0&-H_1&0&0&F_1\\D_1&G_1&0&0&0\end{pmatrix}
 =r\begin{pmatrix}
0&A_1&A_2\\0&0&A_1\\A_1&0&A_2\\0&0&C_1\\0&C_1&C_2\\0&0&F_1\end{pmatrix}+r\begin{pmatrix}D_1&G_1\end{pmatrix}.\\
R_{P_2}H_3L_{P_5}=0
&\Longleftrightarrow 
r(R_{P_2}H_3L_{P_5})=0
\Longleftrightarrow 
r\begin{pmatrix}
H_3&P_2\\P_5&0\end{pmatrix}=r(P_2)+r(P_5)\\
&\Longleftrightarrow 
r\begin{pmatrix}
H_3&F_1Q_2\\R_{N_{11}}R_{D_1}G_1&0\end{pmatrix}
=r(F_1Q_2)+r(R_{N_{11}}R_{D_1}G_1)\\
&\Longleftrightarrow 
r\begin{pmatrix}
0&0&-H_3&F_1Q_2\\D_1&D_2&G_1&0\\0&D_1&0&0\end{pmatrix}
=r(F_1Q_2)+r\begin{pmatrix}D_1&D_2&G_1\\0&D_1&0\end{pmatrix}\\
&\Longleftrightarrow 
r\begin{pmatrix}
0&0&-H_3&F_1Q_3\\D_1&D_2&G_1&0\\0&D_1&0&0\\0&0&0&A_{22}\end{pmatrix}
=r\begin{pmatrix}F_1Q_3\\A_{22}\end{pmatrix}
+r\begin{pmatrix}D_1&D_2&G_1\\0&D_1&0\end{pmatrix}\\
&\Longleftrightarrow 
r\begin{pmatrix}
0&0&-H_3&F_1\\D_1&D_2&G_1&0\\0&D_1&0&0\\
0&0&0&C_1\\0&0&0&R_{A_1}A_2\\0&0&0&A_1\end{pmatrix}
=r\begin{pmatrix}F_1\\C_1\\R_{A_1}A_2\\A_1\end{pmatrix}
+r\begin{pmatrix}D_1&D_2&G_1\\0&D_1&0\end{pmatrix}\\
&\Longleftrightarrow 
r\begin{pmatrix}
0&0&0&0&A_1\\0&0&0&A_1&A_2\\0&0&0&0&C_1\\
0&0&-H_3&0&F_1\\D_1&D_2&G_1&0&0\\0&D_1&0&0&0\end{pmatrix}
=r\begin{pmatrix}0&A_1\\A_1&A_2\\0&C_1\\0&F_1\end{pmatrix}
+r\begin{pmatrix}D_1&D_2&G_1\\0&D_1&0\end{pmatrix}\\
&\Longleftrightarrow 
r\begin{pmatrix}
B_1D_1&B_1D_2&0&0&A_1\\B_2D_1&B_2D_2&0&A_1&A_2\\E_1&E_2&0&0&C_1\\
0&0&-H_1&0&F_1\\D_1&D_2&G_1&0&0\\0&D_1&0&0&0\end{pmatrix}
=r\begin{pmatrix}0&A_1\\A_1&A_2\\0&C_1\\0&F_1\end{pmatrix}
+r\begin{pmatrix}D_1&D_2&G_1\\0&D_1&0\end{pmatrix}.
\end{align*}
\endgroup

Finally, under\eqref{3.4} and\eqref{3.5}, the pair\(X_1=X_1^{(0)},\allowbreak  X_2=X_2^{(0)}\) is a common particular solution of \eqref{3.12} and\eqref{3.13}. Using \(H_4=H_2-F_1X_1^{(0)}G_2-F_1X_2^{(0)}G_1-F_2X_1^{(0)}G_1,\allowbreak \) we establish the equivalence of\eqref{3.6} and\(\eqref{R12}\text{--}\eqref{R19}\)by successive rank transformations. The equivalences involving\eqref{R18} and\eqref{R19} are established assuming that the first seventeen and the first eighteen projector conditions in \((2)\) hold, respectively.
\begin{align*}
R_{\widehat C_3}\widehat E_{11}=0
&\Longleftrightarrow 
r(R_{\widehat C_3}\widehat E_{11})=0
\Longleftrightarrow 
r\begin{pmatrix}\widehat C_3&\widehat E_{11}\end{pmatrix}
=r(\widehat C_3)\\[2mm]
&\Longleftrightarrow 
r\begin{pmatrix}
R_{F_{11}}F_{00}Q_3L_{P_3}&R_{F_{11}}H_4\end{pmatrix}
=r(R_{F_{11}}F_{00}Q_3L_{P_3})\\[2mm]
&\Longleftrightarrow 
r\begin{pmatrix}
F_{11}&F_{00}Q_3L_{P_3}&H_4\end{pmatrix}
=r\begin{pmatrix}
F_{11}&F_{00}Q_3L_{P_3}\end{pmatrix}\\[2mm]
&\Longleftrightarrow 
r\begin{pmatrix}
F_{11}&F_{00}Q_3&H_4\\0&F_1Q_3&0\end{pmatrix}
=r\begin{pmatrix}
F_{11}&F_{00}Q_3\\0&F_1Q_3\end{pmatrix}\\[2mm]
&\Longleftrightarrow 
r\begin{pmatrix}
0&A_1&0\\A_1&A_2&0\\0&F_1&0\\F_1&F_2&H_4\end{pmatrix}
=r\begin{pmatrix}
0&A_1\\A_1&A_2\\0&F_1\\F_1&F_2\end{pmatrix}\\[1mm]
&\Longleftrightarrow 
r\begin{pmatrix}
0&A_1&B_1G_1\\A_1&A_2&B_2G_1+B_1G_2\\
0&F_1&H_1\\F_1&F_2&H_2\end{pmatrix}
=r\begin{pmatrix}
0&A_1\\A_1&A_2\\0&F_1\\F_1&F_2\end{pmatrix}.\\[1mm]
R_{\widehat C_2}\widehat E_{11}L_{P_5}=0
&\Longleftrightarrow 
r(R_{\widehat C_2}\widehat E_{11}L_{P_5})=0
\Longleftrightarrow 
r\begin{pmatrix}
\widehat E_{11}&\widehat C_2\\P_5&0\end{pmatrix}
=r(\widehat C_2)+r(P_5)\\
&\Longleftrightarrow 
r\begin{pmatrix}
H_4&F_{11}&F_{00}Q_2L_{P_2}\\P_5&0&0\end{pmatrix}
=r\begin{pmatrix}
F_{11}&F_{00}Q_2L_{P_2}\end{pmatrix}+r(P_5)\\[1mm]
&\Longleftrightarrow 
r\begin{pmatrix}
0&0&-H_4&F_{11}&F_{00}Q_2L_{P_2}\\
D_1&D_2&G_1&0&0\\0&D_1&0&0&0\end{pmatrix}
=r\begin{pmatrix}
F_{11}&F_{00}Q_2L_{P_2}\end{pmatrix}
+r\begin{pmatrix}
D_1&D_2&G_1\\0&D_1&0\end{pmatrix}\\
&\Longleftrightarrow
r\begin{pmatrix}
0&0&-H_4&F_{11}&F_{00}Q_2\\D_1&D_2&G_1&0&0\\
0&D_1&0&0&0\\0&0&0&0&F_1Q_2\end{pmatrix}
=r\begin{pmatrix}
F_{11}&F_{00}Q_2\\0&F_1Q_2\end{pmatrix}
+r\begin{pmatrix}
D_1&D_2&G_1\\0&D_1&0\end{pmatrix}\\
&\Longleftrightarrow
r\begin{pmatrix}
0&0&0&0&A_1\\0&0&0&A_1&A_2\\0&0&0&0&C_1\\
0&0&0&0&F_1\\0&0&-H_4&F_1&F_2
\\D_1&D_2&G_1&0&0\\0&D_1&0&0&0\end{pmatrix}
=r\begin{pmatrix}
0&A_1\\A_1&A_2\\0&C_1\\0&F_1\\F_1&F_2\end{pmatrix}
+r\begin{pmatrix}D_1&D_2&G_1\\0&D_1&0\end{pmatrix}\\
&\Longleftrightarrow 
r\begin{pmatrix}
B_1D_1&B_1D_2&0&0&A_1\\B_2D_1&B_2D_2&-B_1G_2&A_1&A_2\\
E_1&E_2&0&0&C_1\\0&0&-H_1&0&F_1\\0&0&-H_2&F_1&F_2\\
D_1&D_2&G_1&0&0\\0&D_1&0&0&0\end{pmatrix}
 =r\begin{pmatrix}
0&A_1\\A_1&A_2\\0&C_1\\0&F_1\\F_1&F_2\end{pmatrix}
+r\begin{pmatrix}D_1&D_2&G_1\\0&D_1&0\end{pmatrix}.\\
R_{P_3}\widehat E_{22}=0
&\Longleftrightarrow
r(R_{P_3}\widehat E_{22})=0
\Longleftrightarrow
r\begin{pmatrix}
\widehat E_{22}&P_3\end{pmatrix}=r(P_3)\\
&\Longleftrightarrow 
r\begin{pmatrix}
H_4&F_1Q_3\\G_1&0\end{pmatrix}
=r(F_1Q_3)+r(G_1)
\Longleftrightarrow 
r\begin{pmatrix}
H_4&F_1L_{A_1}\\G_1&0\\0&A_{11}\end{pmatrix}
=r\begin{pmatrix}
F_1L_{A_1}\\A_{11}\end{pmatrix}+r(G_1)\\
&\Longleftrightarrow 
r\begin{pmatrix}
0&0&A_1\\A_1&0&A_2\\
0&H_4&F_1\\0&G_1&0\end{pmatrix}
=r\begin{pmatrix}
0&A_1\\A_1&A_2\\0&F_1\end{pmatrix}+r(G_1)
\Longleftrightarrow 
r\begin{pmatrix}
0&B_1G_2&A_1\\A_1&B_2G_2&A_2\\0&H_2&F_1\\0&G_1&0\end{pmatrix}
=r\begin{pmatrix}0&A_1\\A_1&A_2\\0&F_1\end{pmatrix}+r(G_1).\\
\widehat E_{22}L_{\widehat D_1}=0
&\Longleftrightarrow 
r(\widehat E_{22}L_{\widehat D_1})=0
\Longleftrightarrow 
r\begin{pmatrix}
\widehat D_1\\\widehat E_{22}\end{pmatrix}=r(\widehat D_1)\\
&\Longleftrightarrow 
r\begin{pmatrix}
R_{G_1}G_2L_{G_1}\\H_4L_{G_1}\end{pmatrix}=r(R_{G_1}G_2L_{G_1})
\Longleftrightarrow 
r\begin{pmatrix}
G_1\\R_{G_1}G_2\\H_4\end{pmatrix}
=r\begin{pmatrix}
G_1\\R_{G_1}G_2\end{pmatrix}\\
&\Longleftrightarrow 
r\begin{pmatrix}
G_1&G_2\\0&G_1\\0&H_4\end{pmatrix}
=r\begin{pmatrix}G_1&G_2\\0&G_1\end{pmatrix}
\Longleftrightarrow 
r\begin{pmatrix}G_1&G_2\\0&G_1\\H_1&H_2\end{pmatrix}
=r\begin{pmatrix}G_1&G_2\\0&G_1\end{pmatrix}.\\[1mm]
R_{P_1}\widehat E_{22}L_{\widehat D_2}=0
&\Longleftrightarrow 
r(R_{P_1}\widehat E_{22}L_{\widehat D_2})=0
\Longleftrightarrow 
r\begin{pmatrix}
\widehat E_{22}&P_1\\\widehat D_2&0\end{pmatrix}
=r(P_1)+r(\widehat D_2)\\[1mm]
&\Longleftrightarrow 
r\begin{pmatrix}
H_4L_{G_1}&F_1Q_1\\\widehat Q_2G_2L_{G_1}&0\end{pmatrix}
=r(F_1Q_1)+r(\widehat Q_2G_2L_{G_1})\\[1mm]
&\Longleftrightarrow 
r\begin{pmatrix}
0&0&-H_4&F_1Q_1\\D_1&G_1&G_2&0\\0&0&G_1&0\end{pmatrix}
=r(F_1Q_1)+r\begin{pmatrix}
D_1&G_1&G_2\\0&0&G_1\end{pmatrix}\\[1mm]
&\Longleftrightarrow 
r\begin{pmatrix}
0&0&-H_4&F_1Q_3 L_{A_{22}}\\
D_1&G_1&G_2&0\\0&0&G_1&0\\0&0&0&M_{22}\end{pmatrix}
=r\begin{pmatrix}
F_1Q_3 L_{A_{22}}\\M_{22}\end{pmatrix}
+r\begin{pmatrix}
D_1&G_1&G_2\\0&0&G_1\end{pmatrix}\\[1mm]
&\Longleftrightarrow 
r\begin{pmatrix}
0&0&-H_4&F_1\\D_1&G_1&G_2&0\\0&0&G_1&0\\
0&0&0&R_{M_{11}}(C_2-C_1A_1^\dagger A_2)\\
0&0&0&C_1\\0&0&0&R_{A_1}A_2\\0&0&0&A_1\end{pmatrix}
 =r\begin{pmatrix}
F_1\\R_{M_{11}}(C_2-C_1A_1^\dagger A_2)\\
C_1\\R_{A_1}A_2\\A_1\end{pmatrix}
+r\begin{pmatrix}
D_1&G_1&G_2\\0&0&G_1\end{pmatrix}\\[1mm]
&\Longleftrightarrow 
r\begin{pmatrix}
0&0&0&0&A_1&A_2\\0&0&0&0&0&A_1\\
0&0&0&A_1&0&A_2\\0&0&0&0&0&C_1\\
0&0&0&0&C_1&C_2\\0&0&-H_4&0&0&F_1\\
D_1&G_1&G_2&0&0&0\\0&0&G_1&0&0&0\end{pmatrix}
=r\begin{pmatrix}
0&A_1&A_2\\0&0&A_1\\A_1&0&A_2\\0&0&C_1\\0&C_1&C_2\\0&0&F_1\end{pmatrix}
+r\begin{pmatrix}
D_1&G_1&G_2\\0&0&G_1\end{pmatrix}\\[1mm]
&\Longleftrightarrow 
r\begin{pmatrix}
B_2D_1+B_1D_2&0&0&0&A_1&A_2\\B_1D_1&0&0&0&0&A_1\\
B_2D_1&0&0&A_1&0&A_2\\E_1&0&0&0&0&C_1\\
E_2&0&0&0&C_1&C_2\\0&-H_1&-H_2&0&0&F_1\\
D_1&G_1&G_2&0&0&0\\0&0&G_1&0&0&0\end{pmatrix}
 =r\begin{pmatrix}
0&A_1&A_2\\0&0&A_1\\A_1&0&A_2\\0&0&C_1\\0&C_1&C_2\\0&0&F_1\end{pmatrix}
+r\begin{pmatrix}D_1&G_1&G_2\\0&0&G_1\end{pmatrix}.\\[1mm]
R_{P_2}\widehat E_{22}L_{\widehat D_3}=0
&\Longleftrightarrow 
r(R_{P_2}\widehat E_{22}L_{\widehat D_3})=0
\Longleftrightarrow
r\begin{pmatrix}
\widehat E_{22}&P_2\\\widehat D_3&0\end{pmatrix}
=r(P_2)+r(\widehat D_3)\\[1mm]
&\Longleftrightarrow
r\begin{pmatrix}
H_4L_{G_1}&F_1Q_2\\\widehat Q_3G_2L_{G_1}&0\end{pmatrix}
=r(F_1Q_2)+r(\widehat Q_3G_2L_{G_1})\\[1mm]
&\Longleftrightarrow
r\begin{pmatrix}
0&0&0&-H_4&F_1Q_2\\D_1&D_2&G_1&G_2&0\\
0&D_1&0&0&0\\0&0&0&G_1&0\end{pmatrix}
=r(F_1Q_2)+r\begin{pmatrix}
D_1&D_2&G_1&G_2\\0&D_1&0&0\\0&0&0&G_1\end{pmatrix}\\[1mm]
&\Longleftrightarrow 
r\begin{pmatrix}
0&0&0&-H_4&F_1Q_3\\D_1&D_2&G_1&G_2&0\\
0&D_1&0&0&0\\0&0&0&G_1&0\\0&0&0&0&A_{22}\end{pmatrix}
=r\begin{pmatrix}
F_1Q_3\\A_{22}\end{pmatrix}
+r\begin{pmatrix}
D_1&D_2&G_1&G_2\\0&D_1&0&0\\0&0&0&G_1\end{pmatrix}\\[1mm]
&\Longleftrightarrow 
r\begin{pmatrix}
0&0&0&-H_4&F_1\\D_1&D_2&G_1&G_2&0\\
0&D_1&0&0&0\\0&0&0&G_1&0\\0&0&0&0&C_1\\
0&0&0&0&R_{A_1}A_2\\0&0&0&0&A_1\end{pmatrix}
 =r\begin{pmatrix}
F_1\\C_1\\R_{A_1}A_2\\A_1\end{pmatrix}
+r\begin{pmatrix}
D_1&D_2&G_1&G_2\\0&D_1&0&0\\0&0&0&G_1\end{pmatrix}\\[1mm]
&\Longleftrightarrow 
r\begin{pmatrix}
0&0&0&0&0&A_1\\0&0&0&0&A_1&A_2\\
0&0&0&0&0&C_1\\0&0&0&-H_4&0&F_1\\
D_1&D_2&G_1&G_2&0&0\\0&D_1&0&0&0&0\\
0&0&0&G_1&0&0\end{pmatrix}
 =r\begin{pmatrix}
0&A_1\\A_1&A_2\\0&C_1\\0&F_1\end{pmatrix}
+r\begin{pmatrix}
D_1&D_2&G_1&G_2\\0&D_1&0&0\\0&0&0&G_1\end{pmatrix}\\[1mm]
&\Longleftrightarrow
r\begin{pmatrix}
B_1D_1&B_1D_2&0&0&0&A_1\\B_2D_1&B_2D_2&0&0&A_1&A_2\\
E_1&E_2&0&0&0&C_1\\0&0&-H_1&-H_2&0&F_1\\
D_1&D_2&G_1&G_2&0&0\\0&D_1&0&0&0&0\\
0&0&0&G_1&0&0\end{pmatrix}
 =r\begin{pmatrix}
0&A_1\\A_1&A_2\\0&C_1\\0&F_1\end{pmatrix}
+r\begin{pmatrix}
D_1&D_2&G_1&G_2\\0&D_1&0&0\\0&0&0&G_1\end{pmatrix}.\\[1mm]
R_{(\widehat A_{33},\widehat A_{22})}\widehat E_{44}=0
&\Longleftrightarrow 
r(R_{(\widehat A_{33},\widehat A_{22})}\widehat E_{44})=0\\[1mm]
&\Longleftrightarrow
r\begin{pmatrix}
\widehat A_{33}&\widehat A_{22}&\widehat E_{44}\end{pmatrix}
=r\begin{pmatrix}
\widehat A_{33}&\widehat A_{22}\end{pmatrix}\\[1mm]
&\Longleftrightarrow
r\begin{pmatrix}
\widehat A_{11}&\widehat A_{22}&\widehat E_{33}\end{pmatrix}
=r\begin{pmatrix}
\widehat A_{11}&\widehat A_{22}\end{pmatrix}\\[1mm]
&\Longleftrightarrow 
r\begin{pmatrix}
H_4&F_{22}&\widehat A_{11}&F_1Q_3\\
P_4&0&0&0\end{pmatrix}
=r\begin{pmatrix}
F_{22}&\widehat A_{11}&F_1Q_3
\end{pmatrix}+r(P_4)\\[1mm]
&\Longleftrightarrow 
r\begin{pmatrix}
0&-H_4&F_{22}&\widehat A_{11}&F_1Q_3\\
D_1&G_1&0&0&0\end{pmatrix}
=r\begin{pmatrix}
F_{22}&\widehat A_{11}&F_1Q_3\end{pmatrix}
+r\begin{pmatrix}D_1&G_1\end{pmatrix}\\[1mm]
&\Longleftrightarrow 
r\begin{pmatrix}
0&0&A_1&A_2&0&0\\0&0&0&A_1&0&0\\
0&0&0&C_1&0&0\\0&0&C_1&C_2&0&0\\
0&0&0&0&0&A_1\\0&0&0&0&A_1&A_2\\
0&0&0&F_1&0&0\\0&-H_4&F_1&F_2&0&-F_1\\
D_1&G_1&0&0&0&0\end{pmatrix}
 =r\begin{pmatrix}
A_1&A_2&0&0\\0&A_1&0&0\\0&C_1&0&0\\C_1&C_2&0&0\\
0&0&0&A_1\\0&0&A_1&A_2\\0&F_1&0&0\\F_1&F_2&0&-F_1
\end{pmatrix}+r(D_1,G_1)\\[1mm]
&\Longleftrightarrow 
r\begin{pmatrix}
B_2D_1+B_1D_2&0&A_1&A_2&0&0\\
B_1D_1&0&0&A_1&0&0\\
E_1&0&0&C_1&0&0\\
E_2&0&C_1&C_2&0&0\\
B_1D_2&B_1G_2&0&0&0&A_1\\
B_2D_2&B_2G_2&0&0&A_1&A_2\\
0&-H_1&0&F_1&0&0\\
0&-H_2&F_1&F_2&0&-F_1\\
D_1&G_1&0&0&0&0\end{pmatrix}
 =r\begin{pmatrix}
A_1&A_2&0&0\\0&A_1&0&0\\0&C_1&0&0\\C_1&C_2&0&0\\
0&0&0&A_1\\0&0&A_1&A_2\\0&F_1&0&0\\F_1&F_2&0&-F_1
\end{pmatrix}+r(D_1,G_1).
\end{align*}
If the eighteenth projector condition also holds, then
\begingroup
\begingroup
\begin{align*}
R_{\widehat A_{33}}\widehat E_{44}L_{\widehat B_{33}}=0
&\Longleftrightarrow 
r(R_{\widehat A_{33}}\widehat E_{44}L_{\widehat B_{33}})=0
\Longleftrightarrow 
r\begin{pmatrix}
\widehat E_{44}&\widehat A_{33}\\\widehat B_{33}&0\end{pmatrix}
=r(\widehat A_{33})+r(\widehat B_{33})\\
&\Longleftrightarrow 
r\begin{pmatrix}
\widehat E_{33}&\widehat A_{11}\\
\widehat B_{22}&0\end{pmatrix}
=r(\widehat A_{11})+r(\widehat B_{22})\\
&\Longleftrightarrow 
r\begin{pmatrix}
H_4&F_{22}&\widehat A_{11}\\
P_4&0&0\\
\widehat Q_3(G_2-D_2D_1^\dagger G_1)&0&0\end{pmatrix}
 =r\begin{pmatrix}
F_{22}&\widehat A_{11}\end{pmatrix}
+r\begin{pmatrix}
P_4\\
\widehat Q_3(G_2-D_2D_1^\dagger G_1)\end{pmatrix}\\
&\Longleftrightarrow 
r\begin{pmatrix}
0&A_1&0\\0&C_1&0\\
0&F_1&0\\0&A_2&A_1\\
0&C_2&C_1\\H_4&F_2&F_1\\P_4&0&0\\
\widehat Q_3(G_2-D_2D_1^\dagger G_1)&0&0\end{pmatrix}
 =r\begin{pmatrix}
A_1&0\\C_1&0\\
F_1&0\\A_2&A_1\\
C_2&C_1\\F_2&F_1\end{pmatrix}
+r\begin{pmatrix}
P_4\\
\widehat Q_3(G_2-D_2D_1^\dagger G_1)\end{pmatrix}\\
&\Longleftrightarrow 
r\begin{pmatrix}
0&0&A_1&0\\0&0&C_1&0\\
0&0&F_1&0\\0&0&A_2&A_1\\
0&0&C_2&C_1\\0&-H_4&F_2&F_1\\D_1&G_1&0&0\\
\widehat Q_3D_2&\widehat Q_3G_2&0&0\end{pmatrix}
=r\begin{pmatrix}
A_1&0\\C_1&0\\
F_1&0\\A_2&A_1\\
C_2&C_1\\F_2&F_1\end{pmatrix}
+r\begin{pmatrix}
D_1&G_1\\
\widehat Q_3D_2&\widehat Q_3G_2\end{pmatrix}\\
&\Longleftrightarrow 
r\begin{pmatrix}
0&0&A_1&0&0&0\\
0&0&C_1&0&0&0\\
0&0&F_1&0&0&0\\
D_1&G_1&0&0&0&0\\
0&0&A_2&0&0&A_1\\
0&0&C_2&0&0&C_1\\
0&-H_4&F_2&0&0&F_1\\
D_2&G_2&0&D_1&G_1&0\end{pmatrix}
=r\begin{pmatrix}
A_1&0\\C_1&0\\F_1&0\\A_2&A_1\\C_2&C_1\\F_2&F_1\end{pmatrix}
+r\begin{pmatrix}
D_1&G_1&0&0\\D_2&G_2&D_1&G_1\end{pmatrix}\\
&\Longleftrightarrow
r\begin{pmatrix}
B_1D_1&0&A_1&0&0&0\\
E_1&0&C_1&0&0&0\\
0&-H_1&F_1&0&0&0\\
D_1&G_1&0&0&0&0\\
B_2D_1+B_1D_2&0&A_2&B_1D_1&0&A_1\\
E_2&0&C_2&E_1&0&C_1\\
0&-H_2&F_2&0&-H_1&F_1\\
D_2&G_2&0&D_1&G_1&0\end{pmatrix}
 =r\begin{pmatrix}
A_1&0\\C_1&0\\F_1&0\\A_2&A_1\\C_2&C_1\\F_2&F_1\end{pmatrix}
+r\begin{pmatrix}
D_1&G_1&0&0\\D_2&G_2&D_1&G_1
\end{pmatrix}.
\end{align*}
\endgroup
\endgroup
Similarly, we obtain the following result for system \eqref{1.2}.

\par\noindent\manualanchor{3.2}{Theorem 3.2}\textbf{Theorem 3.2} Let the following dual quaternion matrices be given:\(A=A_1+A_2 \varepsilon \in\mathbb{DQ}^{t \times m},\allowbreak B=B_1+B_2 \varepsilon \in\mathbb{DQ}^{n\times m},\allowbreak C=C_1+C_2 \varepsilon \in\mathbb{DQ}^{t\times l},\allowbreak D=D_1+D_2 \varepsilon \in\mathbb{DQ}^{s\times n},\allowbreak E=E_1+E_2 \varepsilon \in\mathbb{DQ}^{s\times l},\allowbreak F=F_1+F_2 \varepsilon \in\mathbb{DQ}^{t\times q},\allowbreak G=G_1+G_2 \varepsilon \in\mathbb{DQ}^{p\times n},\allowbreak H=H_1+H_2\varepsilon \in\mathbb{DQ}^{p\times q}.\)
Set
\begin{align*}
&A_{11}=R_{A_1} A_2 L_{A_1},
B_{11}=\bigl(B_2-B_1 A_1^\dagger A_2\bigr) L_{A_1},
A_{22}=R_{A_{11}} R_{A_1} C_1,\\
&E_{11}=E_1-D_1 B_1 A_1^\dagger C_1-D_1 B_{11} A_{11}^\dagger R_{A_1} C_1,\\
&E_{22}=B_1 A_1^\dagger+B_{11} A_{11}^\dagger R_{A_1}+D_1^\dagger E_{11} A_{22}^\dagger R_{A_{11}} R_{A_1},\\
&E_3=E_2-D_2 E_{22} C_1-D_1 E_{22} C_2-D_1 B_2 A_1^\dagger C_1+D_1 E_{22} A_2 A_1^\dagger C_1,\\
&M_{00}=R_{A_{22}} R_{A_{11}} R_{A_1} \bigl(C_2-A_2 A_1^\dagger C_1\bigr),
M_{11}=R_{A_1} C_1,
N_1=D_2 L_{D_1},\\
&N_{11}=R_{D_1} N_1,
M_{22}=M_{00} L_{M_{11}},
K_1=E_{22}+D_1^\dagger E_3 M_{22}^\dagger+N_{11}^\dagger E_3 A_{22}^\dagger,\\
&K_2=B_2 A_1^\dagger+D_1^\dagger E_3 \bigl(M_{11}^\dagger-M_{22}^\dagger M_{00} M_{11}^\dagger\bigr)-D_1^\dagger N_1 N_{11}^\dagger E_3 M_{11}^\dagger,\\[0.5mm]
&Q_1=R_{M_{22}} R_{A_{22}} R_{A_{11}} R_{A_1},
Q_2=R_{A_{22}} R_{A_{11}} R_{A_1},
Q_3=R_{A_{11}} R_{A_1},\\
&P_1=Q_1 F_1,
P_2=Q_2 F_1,
P_3=Q_3 F_1,
P_4=G_1 L_{D_1},
P_5=P_4 L_{N_{11}},
P_6=P_3 L_{P_2},\\
&P_7=P_2 L_{P_1},
H_3=H_1-G_1 K_1 F_1,
V_3^{(0)}=P_5^\dagger H_3 P_6^\dagger,
V_2^{(0)}=P_4^\dagger \bigl(H_3-P_5 V_3^{(0)} P_3\bigr) P_7^\dagger\\
&V_1^{(0)}=G_1^\dagger \bigl(H_3-P_4 V_2^{(0)} P_2-P_5 V_3^{(0)} P_3\bigr) P_1^\dagger,
X_1^{(0)}=K_1+V_1^{(0)}+V_2^{(0)}+V_3^{(0)},\\
&X_2^{(0)}=K_2-X_1^{(0)} A_2 A_1^\dagger-D_1^\dagger D_1 V_1^{(0)} R_{M_{22}} M_{00} M_{11}^\dagger-D_1^\dagger N_1 L_{N_{11}} V_3^{(0)} A_{22} M_{11}^\dagger,\\
&\widehat P_1=R_{P_1} Q_1,
\widehat P_2=R_{P_7} \bigl(Q_2-P_2 P_1^\dagger\bigr),
\widehat P_3=P_1^\dagger-P_7^\dagger P_2 P_1^\dagger,
\widehat P_5=L_{D_1} L_{N_{11}}\\
&\widehat P_4=R_{P_6} \bigl(Q_3-P_3 \bigl(\widehat P_3+P_7^\dagger\bigr)\bigr),
\widehat Q_1=L_{G_1},
\widehat Q_2=L_{P_4} L_{D_1},
\widehat Q_3=L_{P_5} \widehat P_5,\\
&F_{00}=F_2-A_2 A_1^\dagger F_1,
F_{11}=R_{A_1} F_1,
F_{22}=R_{M_{11}} F_{11},
F_{33}=F_{11} L_{F_{22}},\\
&H_4=H_2-G_2 X_1^{(0)} F_1-G_1 \bigl(X_2^{(0)} F_1+X_1^{(0)} F_2\bigr),
\widehat C_1=\widehat P_1 F_{00} L_{F_{11}},\\
&\widehat C_2=\widehat P_2 F_{00} L_{F_{11}},
\widehat C_3=\widehat P_4 F_{00} L_{F_{11}},
\widehat D_i=R_{G_1} G_2 \widehat Q_i(i=1,2,3),\\
&\widehat E_{11}=H_4 L_{F_{11}},
\widehat E_{22}=R_{G_1} H_4,
\widehat E_{33}=R_{P_4} H_4 L_{F_{22}},\\
&\widehat A_{11}=\widehat P_1 \bigl(F_{00}-\bigl(C_2-A_2 A_1^\dagger C_1\bigr) M_{11}^\dagger F_1\bigr) L_{F_{22}},
\widehat A_{22}=P_3 L_{F_{22}},\\
&\widehat A_{33}=R_{\widehat C_1} \widehat A_{11},
\widehat B_{11}=R_{P_4} G_1,
\widehat B_{22}=R_{P_4} \bigl(G_2-G_1 D_1^\dagger D_2\bigr) \widehat Q_3,\\
&\widehat B_{33}=\widehat B_{22} L_{\widehat D_3},
U_5^{(0)}=\widehat B_{11}^\dagger R_{P_4} \widehat E_{11} \widehat C_1^\dagger,
U_2^{(0)}=\widehat D_3^\dagger \widehat E_{22} L_{P_2} P_6^\dagger,\\
&\widehat E_{44}=\widehat E_{33}-\widehat B_{11} U_5^{(0)} \widehat A_{11}-\widehat B_{22} U_2^{(0)} \widehat A_{22},
\widehat M_{11}=\widehat C_3 L_{\widehat C_2},
\widehat M_{22}=\widehat A_{22} L_{\widehat A_{33}}.
\end{align*}
Then the following statements are equivalent:

(1) System \eqref{1.2} is consistent.

(2)
\begin{align*}
B_1 L_{A_1}=0,\;B_{11} L_{A_{11}}=0,\;R_{D_1} E_1=0,\;E_{11} L_{A_{22}}=0,&\\
R_{D_1} E_3 L_{A_{22}}=0,\;R_{N_{11}} R_{D_1} E_3=0,\;E_3 L_{M_{11}} L_{M_{22}}=0,&\\
H_3 L_{P_3}=0,\;R_{G_1} H_3=0,\;R_{P_4} H_3 L_{P_1}=0,\;R_{P_5} H_3 L_{P_2}=0,&\\
\widehat E_{11} L_{\widehat C_3}=0,\;R_{P_5} \widehat E_{11} L_{\widehat C_2}=0,\;
\widehat E_{22} L_{P_3}=0,\;R_{\widehat D_1} \widehat E_{22}=0,&\\
R_{\widehat D_2} \widehat E_{22} L_{P_1}=0,\;
R_{\widehat D_3} \widehat E_{22} L_{P_2}=0,\;
\widehat E_{44}L_{\binom{\widehat A_{33}}{\widehat A_{22}}}=0,\;
R_{\widehat B_{33}} \widehat E_{44} L_{\widehat A_{33}}=0.&
\end{align*}

(3)
\begin{align*}
&r\begin{pmatrix}
A_1\\
B_1
\end{pmatrix}=r(A_1),
r\begin{pmatrix}
0&A_1\\
A_1&A_2\\
B_1&B_2
\end{pmatrix}
=r\begin{pmatrix}
0&A_1\\
A_1&A_2
\end{pmatrix},
\\[1mm]
&r\begin{pmatrix}
E_1&D_1
\end{pmatrix}=r(D_1),
r\begin{pmatrix}
0&A_1&0\\
C_1&A_2&A_1\\
E_1&D_1 B_2&D_1 B_1
\end{pmatrix}
=r\begin{pmatrix}
0&A_1&0\\
A_1&A_2&C_1
\end{pmatrix}.
\\[1mm]
&r\begin{pmatrix}
0&A_1&0&0\\
D_2 B_1&D_2 B_2&E_2&D_1\\
A_1&A_2&C_1&0
\end{pmatrix}
=r\begin{pmatrix}
0&A_1&0\\
A_1&A_2&C_1
\end{pmatrix}+r(D_1),
\\[1mm]
&r\begin{pmatrix}
0&D_1&E_1\\
D_1&D_2&E_2
\end{pmatrix}
=r\begin{pmatrix}
0&D_1\\
D_1&D_2
\end{pmatrix},
\end{align*}
\begingroup
\setlength{\arraycolsep}{3pt}
\begin{align*}
\\
&r\begin{pmatrix}
0&0&A_1&0&0\\
A_1&0&0&0&C_1\\
A_2&A_1&A_2&C_1&C_2\\
D_1 B_2+D_2 B_1&D_1 B_1&D_1 B_2&E_1&E_2
\end{pmatrix}
=r\begin{pmatrix}
0&0&A_1&0&0\\
A_1&0&0&0&C_1\\
A_2&A_1&A_2&C_1&C_2
\end{pmatrix},
\\
&r\begin{pmatrix}
0&A_1&0\\
A_1&A_2&F_1\\
G_1 B_1&G_1 B_2&H_1
\end{pmatrix}
=r\begin{pmatrix}
0&A_1&0\\
A_1&A_2&F_1
\end{pmatrix},
r\begin{pmatrix}
G_1&H_1
\end{pmatrix}=r(G_1),
\\
&r\begin{pmatrix}
D_1 B_2+D_2 B_1&D_1 B_1&D_1 B_2&E_1&E_2&0&D_1\\
0&0&0&0&0&-H_1&G_1\\
0&0&A_1&0&0&0&0\\
A_1&0&0&0&C_1&0&0\\
A_2&A_1&A_2&C_1&C_2&F_1&0 \end{pmatrix}
 =r\begin{pmatrix}
0&0&A_1&0&0&0\\
A_1&0&0&0&C_1&0\\
A_2&A_1&A_2&C_1&C_2&F_1
\end{pmatrix}
+r\begin{pmatrix}
D_1\\
G_1
\end{pmatrix},
\\[1mm]
&r\begin{pmatrix}
D_1 B_1&D_1 B_2&E_1&0&D_1&0\\
D_2 B_1&D_2 B_2&E_2&0&D_2&D_1\\
0&0&0&-H_1&G_1&0\\
0&A_1&0&0&0&0\\
A_1&A_2&C_1&F_1&0&0 \end{pmatrix}
=r\begin{pmatrix}
0&A_1&0&0\\
A_1&A_2&C_1&F_1
\end{pmatrix}
+r\begin{pmatrix}
D_1&0\\
D_2&D_1\\
G_1&0
\end{pmatrix},
\\[1mm]
&r\begin{pmatrix}
0&A_1&0&F_1\\
A_1&A_2&F_1&F_2\\
G_1 B_1&G_1 B_2+G_2 B_1&H_1&H_2
\end{pmatrix}
=r\begin{pmatrix}
0&A_1&0&F_1\\
A_1&A_2&F_1&F_2
\end{pmatrix},
\\[1mm]
&r\begin{pmatrix}
D_1 B_1&D_1 B_2&E_1&0&0&D_1&0\\
D_2 B_1&D_2 B_2&E_2&0&0&D_2&D_1\\
0&-G_2 B_1&0&-H_1&-H_2&G_1&0\\
0&A_1&0&0&F_1&0&0\\
A_1&A_2&C_1&F_1&F_2&0&0 \end{pmatrix}
= r\begin{pmatrix}
0&A_1&0&0&F_1\\
A_1&A_2&C_1&F_1&F_2
\end{pmatrix}
+r\begin{pmatrix}
D_1&0\\
D_2&D_1\\
G_1&0
\end{pmatrix},
\\[1mm]
&r\begin{pmatrix}
0&A_1&0&0\\
G_2 B_1&G_2 B_2&H_2&G_1\\
A_1&A_2&F_1&0
\end{pmatrix}
=r\begin{pmatrix}
0&A_1&0\\
A_1&A_2&F_1
\end{pmatrix}+r(G_1),
r\begin{pmatrix}
G_1&0&H_1\\
G_2&G_1&H_2
\end{pmatrix}
=r\begin{pmatrix}
G_1&0\\
G_2&G_1
\end{pmatrix},
\\[1mm]
&r\begin{pmatrix}
D_1 B_2+D_2 B_1&D_1 B_1&D_1 B_2&E_1&E_2&0&D_1&0\\
0&0&0&0&0&-H_1&G_1&0\\
0&0&0&0&0&-H_2&G_2&G_1\\
0&0&A_1&0&0&0&0&0\\
A_1&0&0&0&C_1&0&0&0\\
A_2&A_1&A_2&C_1&C_2&F_1&0&0  \end{pmatrix}
 = r\begin{pmatrix}
0&0&A_1&0&0&0\\
A_1&0&0&0&C_1&0\\
A_2&A_1&A_2&C_1&C_2&F_1
\end{pmatrix}
+r\begin{pmatrix}
D_1&0\\
G_1&0\\
G_2&G_1
\end{pmatrix},
\\[1mm]
&r\begin{pmatrix}
D_1 B_1&D_1 B_2&E_1&0&D_1&0&0\\
D_2 B_1&D_2 B_2&E_2&0&D_2&D_1&0\\
0&0&0&-H_1&G_1&0&0\\
0&0&0&-H_2&G_2&0&G_1\\
0&A_1&0&0&0&0&0\\
A_1&A_2&C_1&F_1&0&0&0 \end{pmatrix}
= r\begin{pmatrix}
0&A_1&0&0\\
A_1&A_2&C_1&F_1
\end{pmatrix}
+r\begin{pmatrix}
D_1&0&0\\
D_2&D_1&0\\
G_1&0&0\\
G_2&0&G_1
\end{pmatrix},
\\[1mm]
&r\begin{pmatrix}
D_1 B_2+D_2 B_1&D_1 B_1&E_1&E_2&D_2 B_1&D_2 B_2&0&0&D_1\\
0&0&0&0&G_2 B_1&G_2 B_2&-H_1&-H_2&G_1\\
A_1&0&0&C_1&0&0&0&F_1&0\\
A_2&A_1&C_1&C_2&0&0&F_1&F_2&0\\
0&0&0&0&0&A_1&0&0&0\\
0&0&0&0&A_1&A_2&0&-F_1&0
\end{pmatrix}
= r\begin{pmatrix}
A_1&0&0&C_1&0&0&0&F_1\\
A_2&A_1&C_1&C_2&0&0&F_1&F_2\\
0&0&0&0&0&A_1&0&0\\
0&0&0&0&A_1&A_2&0&-F_1
\end{pmatrix}+r\begin{pmatrix}
D_1\\
G_1
\end{pmatrix},\\[1mm]
&r\begin{pmatrix}
D_1 B_1&E_1&0&D_1&D_1 B_2+D_2 B_1&E_2&0&D_2\\
0&0&-H_1&G_1&0&0&-H_2&G_2\\
A_1&C_1&F_1&0&A_2&C_2&F_2&0\\
0&0&0&0&D_1 B_1&E_1&0&D_1\\
0&0&0&0&0&0&-H_1&G_1\\
0&0&0&0&A_1&C_1&F_1&0
\end{pmatrix}
= r\begin{pmatrix}
A_1&C_1&F_1&A_2&C_2&F_2\\
0&0&0&A_1&C_1&F_1
\end{pmatrix}
+r\begin{pmatrix}
D_1&D_2\\
G_1&G_2\\
0&D_1\\
0&G_1
\end{pmatrix}.
\end{align*}
\endgroup
In this case, the general solution to system \eqref{1.2} is \(X=X_1+X_2\varepsilon\), where
\begin{align*}
X_1&=K_1+V_1 Q_1+L_{D_1} V_2 Q_2+\widehat P_5 V_3 Q_3\\
X_2&=K_2-X_1 A_2 A_1^\dagger-D_1^\dagger D_1 V_1 R_{M_{22}} M_{00} M_{11}^\dagger
-D_1^\dagger N_1 L_{N_{11}} V_3 A_{22} M_{11}^\dagger+V_4 R_{M_{11}} R_{A_1}+L_{D_1} V_5 R_{A_1}
\end{align*}
where
\begin{align*}
V_1&=G_1^\dagger \bigl(H_3-P_4 V_2 P_2-P_5 V_3 P_3\bigr) P_1^\dagger+U_5 R_{P_1}+L_{G_1} U_6,\\
V_2&=P_4^\dagger \bigl(H_3-P_5 V_3 P_3\bigr) P_7^\dagger+U_3 R_{P_7}+L_{P_4} U_4,\\
V_3&=P_5^\dagger H_3 P_6^\dagger+U_1 R_{P_6}+L_{P_5} U_2,\\
V_4&=G_1^\dagger \bigl(\widehat E_3-P_4 V_5 F_{11}\bigr) F_{22}^\dagger+\Gamma_{16} R_{F_{22}}+L_{G_1} \Gamma_{17},\\
V_5&=P_4^\dagger \widehat E_3 F_{33}^\dagger+\Gamma_{14} R_{F_{33}}+L_{P_4} \Gamma_{15},\\
\widehat E_3&=H_2-G_1 K_2 F_1-G_2 X_1 F_1-G_1 X_1 F_{00}
+G_1 D_1^\dagger D_1 V_1 R_{M_{22}} M_{00} M_{11}^\dagger F_1
+G_1 D_1^\dagger N_1 L_{N_{11}} V_3 A_{22} M_{11}^\dagger F_1.\\
U_1&=P_5^\dagger \widehat E_{11} \widehat M_{11}^\dagger+\Gamma_6 R_{\widehat M_{11}}+L_{P_5} \Gamma_7,\\
U_2&=U_2^{(0)}+\widehat B_{33}^\dagger \widehat E_{44} \widehat M_{22}^\dagger
+\Gamma_1 R_{P_6}+L_{\widehat D_3} \Gamma_2 R_{\widehat M_{22}}
+L_{\widehat D_3} L_{\widehat B_{33}} \Gamma_3,\\
U_3&=P_4^\dagger \bigl(\widehat E_{11}-G_1 U_5 \widehat C_1-P_5 U_1 \widehat C_3\bigr) \widehat C_2^\dagger+\Gamma_8 R_{\widehat C_2}+L_{P_4} \Gamma_9,\\
U_4&=\widehat D_2^\dagger \bigl(\widehat E_{22}-\widehat D_3 U_2 P_3\bigr) P_7^\dagger
+\Gamma_{10} R_{P_7}+L_{\widehat D_2} \Gamma_{11}-\widehat P_5 U_1 R_{P_6} P_3 P_7^\dagger,\\
U_5&=U_5^{(0)}+\widehat B_{11}^\dagger \bigl(\widehat E_{44}
-\widehat B_{22} \bigl(U_2-U_2^{(0)}\bigr) \widehat A_{22}\bigr) \widehat A_{33}^\dagger
+\Gamma_4 R_{\widehat A_{33}} R_{\widehat C_1}+L_{\widehat B_{11}} \Gamma_5,\\
U_6&=\widehat D_1^\dagger \bigl(\widehat E_{22}-\widehat D_3 U_2 P_3-\widehat D_2 \bigl(U_4+\widehat P_5 U_1 R_{P_6} P_3 P_7^\dagger\bigr) P_2\bigr) P_1^\dagger
+\Gamma_{12} R_{P_1}
+L_{\widehat D_1} \Gamma_{13}
-L_{D_1} U_3 R_{P_7} P_2 P_1^\dagger\\
&\quad
-\widehat P_5 U_1 R_{P_6} P_3 \widehat P_3
\end{align*}
where \(\Gamma_i\in\mathbb H^{n\times t}(i=1,\allowbreak \ldots,\allowbreak 17)\) are arbitrary matrices over \(\mathbb{H}\) of appropriate sizes.

\section{Special Cases and Corollaries}

\noindent As an application of the results for \eqref{1.1}, we investigate systems of dual quaternion matrix equations with separate left and right constraints and their \(\eta\)-Hermitian common solutions. These systems can be viewed as special cases of \eqref{1.1}.

\par\noindent\manualanchor{4.1}{Corollary 4.1}\textbf{Corollary 4.1} Consider the system of dual quaternion matrix equations \((AX,\allowbreak XD,\allowbreak FXG)=(B,\allowbreak E,\allowbreak H)\), with the following given matrices: \(A=A_1+A_2\varepsilon\in\mathbb{DQ}^{m\times n},\allowbreak B=B_1+B_2\varepsilon\in\mathbb{DQ}^{m\times t},\allowbreak F=F_1+F_2\varepsilon\in\mathbb{DQ}^{s\times n},\allowbreak D=D_1+D_2\varepsilon\in\mathbb{DQ}^{t\times l},\allowbreak E=E_1+E_2\varepsilon\in\mathbb{DQ}^{n\times l},\allowbreak G=G_1+G_2\varepsilon\in\mathbb{DQ}^{t\times q},\allowbreak H=H_1+H_2\varepsilon\in\mathbb{DQ}^{s\times q}.\)
Set
\begin{align*}
&A_{11}=R_{A_1}A_2L_{A_1},B_{11}=R_{A_1}(B_2-A_2A_1^\dagger B_1),
A_{22}=L_{A_1}L_{A_{11}},\\
&N_1=R_{D_1}D_2, 
N_{11}=N_1L_{D_1},
E_{11}=E_1-A_1^\dagger B_1D_1-L_{A_1}A_{11}^\dagger B_{11}D_1,\\
&E_{22}=A_1^\dagger B_1+L_{A_1}A_{11}^\dagger B_{11}+A_{22}E_{11}D_1^\dagger,
K_1=E_{22}+A_{22}E_3N_{11}^\dagger,\\
&E_3=E_2-E_{22}D_2-A_1^\dagger B_2D_1+A_1^\dagger A_2E_{22}D_1,
K_2=A_1^\dagger B_2+L_{A_1}(E_3-E_3N_{11}^\dagger N_1)D_1^\dagger,\\
&P_3=F_1A_{22},P_4=R_{D_1}G_1,P_5=R_{N_{11}}P_4,
H_3=H_1-F_1K_1G_1,\\
&V_3^{(0)}=P_3^\dagger H_3P_5^\dagger,
X_1^{(0)}=K_1+V_3^{(0)},
X_2^{(0)}=K_2-A_1^\dagger A_2X_1^{(0)}-V_3^{(0)}N_1D_1^\dagger,\\
&F_{00}=F_2-F_1A_1^\dagger A_2,F_{11}=F_1L_{A_1},
\widehat P_4=A_{22}L_{P_3},\widehat Q_3=R_{N_{11}}R_{D_1}R_{P_5},
\widehat C_3=R_{F_{11}}F_{00}\widehat P_4,\\
&H_4=H_2-F_1X_1^{(0)}G_2-(F_1X_2^{(0)}+F_2X_1^{(0)})G_1,
\widehat B_{22}=\widehat Q_3(G_2-D_2D_1^\dagger G_1)L_{P_4}.
\end{align*}
Then the following statements are equivalent:

(1) The system of dual quaternion matrix equations \((AX,\allowbreak XD,\allowbreak FXG)=(B,\allowbreak E,\allowbreak H)\) is consistent.

(2)
\begin{align*}
R_{A_1}B_1=0,\;R_{A_{11}}B_{11}=0,\;E_1L_{D_1}=0,&\\
R_{A_{22}}E_{11}=0,\;R_{A_{22}}E_3L_{D_1}=0,\;E_3L_{D_1}L_{N_{11}}=0,&\\
R_{L_{A_1}}E_3=0,\;R_{P_3}H_3=0,H_3L_{P_5}=0,\;R_{\widehat C_3}R_{F_{11}}H_4=0,&\\
R_{F_{11}}H_4L_{P_5}=0,\;R_{P_3}H_4L_{P_4}=0,\;H_4L_{P_4}L_{\widehat B_{22}}=0.
\end{align*}

(3)
\begin{align*}
&r\begin{pmatrix}A_1&B_1\end{pmatrix}=r(A_1),
r\begin{pmatrix} 0&A_1&B_1\\ A_1&A_2&B_2 \end{pmatrix} = r\begin{pmatrix} 0&A_1\\ A_1&A_2 \end{pmatrix},
r\begin{pmatrix} E_1\\ D_1 \end{pmatrix} =r(D_1),
\\
&r\begin{pmatrix} A_1&B_2D_1-A_2E_1\\ 0&B_1D_1-A_1E_1 \end{pmatrix} =r(A_1),
r\begin{pmatrix} 0&B_1D_2-A_1E_2\\ A_1&B_2D_2-A_2E_2\\ 0&D_1 \end{pmatrix}=r(A_1)+r(D_1),
\\
&r\begin{pmatrix} 0&D_1\\ D_1&D_2\\ E_1&E_2 \end{pmatrix} = r\begin{pmatrix} 0&D_1\\ D_1&D_2 \end{pmatrix},
r(B_1D_2+B_2D_1-A_1E_2-A_2E_1)=0.
\\
&r\begin{pmatrix}0&F_1&H_1\\A_1&A_2&B_2G_1\\0&A_1&B_1G_1\end{pmatrix}=r\begin{pmatrix}0&A_1\\A_1&A_2\\0&F_1\end{pmatrix},
r\begin{pmatrix}0&D_1&0\\G_1&D_2&D_1\\H_1&F_1E_2&F_1E_1\end{pmatrix}=r\begin{pmatrix}0&D_1&0\\D_1&D_2&G_1\end{pmatrix},
\\
&r\begin{pmatrix}0&A_1&A_2&B_2G_1+B_1G_2\\0&0&A_1&B_1G_1\\A_1&0&A_2&B_2G_1\\0&0&F_1&H_1\\0&F_1&F_2&H_2\end{pmatrix}=r\begin{pmatrix}0&A_1&A_2\\0&0&A_1\\A_1&0&A_2\\0&0&F_1\\0&F_1&F_2\end{pmatrix},
\\
&r\begin{pmatrix}0&D_1&0&0\\D_1&D_2&G_1&0\\A_2E_1&A_2E_2&B_2G_1+B_1G_2&A_1\\F_2E_1&F_2E_2&H_2&F_1\end{pmatrix}=r\begin{pmatrix}0&D_1&0\\D_1&D_2&G_1\end{pmatrix}+r\begin{pmatrix}A_1\\F_1\end{pmatrix},
\\
&r\begin{pmatrix}A_1&A_2&B_2D_2&B_2G_2\\0&A_1&B_1D_2&B_1G_2\\0&F_1&F_1E_2+F_2E_1&H_2\\0&0&D_1&G_1\end{pmatrix}=r\begin{pmatrix}A_1&A_2\\0&A_1\\0&F_1\end{pmatrix}+r\begin{pmatrix}D_1&G_1\end{pmatrix},
\\
&r\begin{pmatrix}0&0&D_1&0&0\\D_1&0&0&0&G_1\\D_2&D_1&D_2&G_1&G_2\\F_1E_2+F_2E_1&F_1E_1&F_1E_2&H_1&H_2\end{pmatrix}=r\begin{pmatrix}0&0&D_1&0&0\\D_1&0&0&0&G_1\\D_2&D_1&D_2&G_1&G_2\end{pmatrix}.
\end{align*}
In this case, the general solution of \((AX,\allowbreak XD,\allowbreak FXG)=(B,\allowbreak E,\allowbreak H)\) is \(X=X_1+X_2\varepsilon\), where
\begin{align*}
\begin{aligned}
X_1&=K_1+A_{22}V_3R_{N_{11}}R_{D_1},\\
X_2&=K_2-A_1^\dagger A_2X_1
-A_{22}V_3R_{N_{11}}N_1D_1^\dagger
+L_{A_1}V_5R_{D_1},\\
V_3&=V_3^{(0)}+L_{P_3}U_1+U_2R_{P_5},\\
U_2&=P_3^\dagger H_4L_{P_4}\widehat B_{22}^\dagger
+L_{P_3}\Gamma_1+\Gamma_2R_{\widehat B_{22}},\\
U_1&=\widehat C_3^\dagger R_{F_{11}}H_4P_5^\dagger
+L_{\widehat C_3}\Gamma_3+\Gamma_4R_{P_5},\\
V_5&=F_{11}^\dagger\bigl[H_4-F_{00}\widehat P_4U_1P_5
-P_3U_2\widehat Q_3(G_2-D_2D_1^\dagger G_1)\bigr]P_4^\dagger
+L_{F_{11}}\Gamma_5+\Gamma_6R_{P_4}.
\end{aligned}
\tag{4.1}\label{4.1}
\end{align*}
Here, \(\Gamma_j\in\mathbb H^{n\times t}(j =1,\allowbreak \ldots,\allowbreak 6)\) are arbitrary and mutually independent matrices over \(\mathbb{H}\).

\par\noindent\textit{Proof.} Replacing \(C\) in system \eqref{1.1} by \(I_n=I_n+0\varepsilon\), while leaving the other coefficients unchanged, yields the system considered in this corollary. Under this substitution, the auxiliary matrices defined in \eqref{3.1} and \eqref{3.2} of Theorem~\ref{Theorem 3.1} satisfy
\begin{align*}
M_{11}=L_{A_1},M_{00}=M_{22}=0,Q_1=Q_2=P_1=P_2=P_7=0,Q_3=A_{22},P_6=P_3.
\end{align*}
The terms containing the parameters associated with the vanishing coefficients therefore disappear. Under the first nine conditions in (2), the first five component equations have the general solution obtained from the displayed formulas for \(X_1,\allowbreak X_2,\allowbreak V_3\), with \(U_1,\allowbreak U_2,\allowbreak V_5\) arbitrary. Substitution into the sixth component equation gives
\begin{align*}
F_{11}V_5P_4+F_{00}\widehat P_4U_1P_5+P_3U_2\widehat Q_3(G_2-D_2D_1^\dagger G_1)=H_4.
\end{align*}
Since \(R_{F_{11}}P_3=0\) and \(P_5L_{P_4}=0\), this equation is solvable for \(V_5\) if and only if
\begin{align*}
\widehat C_3U_1P_5=R_{F_{11}}H_4, P_3U_2\widehat B_{22}=H_4L_{P_4}.
\end{align*}
The consistency conditions for these two equations are precisely the last four conditions in (2). Applying the Moore--Penrose solution formula to them and then to the equation for \(V_5\) gives \eqref{4.1}. This proves \((1)\Leftrightarrow(2)\).
Specializing the block rank identities in the proof of Theorem~\ref{Theorem 3.1} and eliminating the resulting zero and identity blocks gives (3). The reductions are made under the preceding conditions, so the complete condition groups are equivalent, proving \((2)\Leftrightarrow(3)\). In \eqref{4.1}, \(U_1,\allowbreak U_2\) are determined first, followed by \(V_3,\allowbreak V_5\), which then determine \(X_1,\allowbreak X_2\).

\par\noindent\manualanchor{4.2}{Corollary 4.2}\textbf{Corollary 4.2}
Consider the system 
\((AX,\allowbreak XD,\allowbreak FXF^{\eta *})
=(B,\allowbreak E,\allowbreak H)\), where \(H=H^{\eta *}\),
 and seek its \(\eta\)-Hermitian solutions. Let the following dual quaternion matrices be given:
 \(A=A_1+A_2\varepsilon,\allowbreak \ B=B_1+B_2\varepsilon\in\mathbb{DQ}^{m\times n},\allowbreak D=D_1+D_2\varepsilon,\allowbreak \ E=E_1+E_2\varepsilon\in\mathbb{DQ}^{n\times l},\allowbreak F=F_1+F_2\varepsilon\in\mathbb{DQ}^{s\times n},\allowbreak H=H_1+H_2\varepsilon\in\mathbb{DQ}^{s\times s}.\)

Set \(\overline A_i=\begin{pmatrix}A_i\\D_i^{\eta *}\end{pmatrix},\overline B_i=\begin{pmatrix}B_i\\E_i^{\eta *}\end{pmatrix}\in\mathbb{H}^{(m+l)\times n},(i=1,2),\) and define \(\overline A=\overline A_1+\overline A_2\varepsilon,\allowbreak \overline B=\overline B_1+\overline B_2\varepsilon,\allowbreak \) and put
\begin{align*}
&A_{11}=R_{\overline A_1}\overline A_2L_{\overline A_1},
B_{11}=R_{\overline A_1}(\overline B_2-\overline A_2\overline A_1^\dagger \overline B_1),
A_{22}=L_{\overline A_1}L_{A_{11}},\\
&N_1=R_{\overline A_1^{\eta *}}\overline A_2^{\eta *},
N_{11}=N_1L_{\overline A_1^{\eta *}},
E_{11}=\overline B_1^{\eta *}-\overline A_1^\dagger \overline B_1\overline A_1^{\eta *}
-L_{\overline A_1}A_{11}^\dagger B_{11}\overline A_1^{\eta *},\\
&E_{22}=\overline A_1^\dagger \overline B_1+L_{\overline A_1}A_{11}^\dagger B_{11}
+A_{22}E_{11}(\overline A_1^{\eta *})^\dagger,
K_1=E_{22}+A_{22}E_3N_{11}^\dagger,\\
&E_3=\overline B_2^{\eta *}-E_{22}\overline A_2^{\eta *}-\overline A_1^\dagger \overline B_2\overline A_1^{\eta *}+\overline A_1^\dagger \overline A_2E_{22}\overline A_1^{\eta *},
K_2=\overline A_1^\dagger \overline B_2+L_{\overline A_1}(E_3-E_3N_{11}^\dagger N_1)(\overline A_1^{\eta *})^\dagger,\\
&P_3=F_1A_{22},
P_4=R_{\overline A_1^{\eta *}}F_1^{\eta *},
P_5=R_{N_{11}}P_4,
H_3=H_1-F_1K_1F_1^{\eta *},\\
&V_3^{(0)}=P_3^\dagger H_3P_5^\dagger,
T_1^{(0)}=K_1+V_3^{(0)},
T_2^{(0)}=K_2-\overline A_1^\dagger \overline A_2T_1^{(0)}-V_3^{(0)}N_1(\overline A_1^{\eta *})^\dagger,\\
&F_{00}=F_2-F_1\overline A_1^\dagger \overline A_2,
F_{11}=F_1L_{\overline A_1},
\widehat P_4=A_{22}L_{P_3},
\widehat Q_3=R_{N_{11}}R_{\overline A_1^{\eta *}}R_{P_5},
\widehat C_3=R_{F_{11}}F_{00}\widehat P_4,\\
&H_4=H_2-F_1T_1^{(0)}F_2^{\eta *}-(F_1T_2^{(0)}+F_2T_1^{(0)})F_1^{\eta *},
\widehat B_{22}=\widehat Q_3(F_2^{\eta *}-\overline A_2^{\eta *}(\overline A_1^{\eta *})^\dagger F_1^{\eta *})L_{P_4}.
\end{align*}
Then the following statements are equivalent:

(1) The system
\begin{align*}
\begin{cases}
AX=B,\\
XD=E,\\
FXF^{\eta *}=H,\\
\end{cases}
\tag{4.2}\label{4.2}
\end{align*}
has an \(\eta\)-Hermitian solution.

(2)
\begin{align*}
R_{\overline A_1}\overline B_1=0,R_{A_{11}}B_{11}=0,
R_{A_{22}}E_{11}=0,R_{A_{22}}E_3L_{\overline A_1^{\eta *}}=0,&\\
R_{L_{\overline A_1}}E_3=0,R_{P_3}H_3=0,
R_{\widehat C_3}R_{F_{11}}H_4=0,R_{F_{11}}H_4L_{P_5}=0.&
\end{align*}

(3)
\begingroup
\begin{align*}
&r\begin{pmatrix}
A_1&B_1\\
D_1^{\eta *}&E_1^{\eta *}
\end{pmatrix}=r\begin{pmatrix}
A_1\\
D_1^{\eta *}
\end{pmatrix},
r\begin{pmatrix}
0&A_1&B_1\\
0&D_1^{\eta *}&E_1^{\eta *}\\
A_1&A_2&B_2\\
D_1^{\eta *}&D_2^{\eta *}&E_2^{\eta *}
\end{pmatrix} = r\begin{pmatrix}
0&A_1\\
0&D_1^{\eta *}\\
A_1&A_2\\
D_1^{\eta *}&D_2^{\eta *}
\end{pmatrix},\\[1mm]
&r\begin{pmatrix}
A_1&B_2A_1^{\eta *}-A_2B_1^{\eta *}&B_2D_1-A_2E_1\\
D_1^{\eta *}&E_2^{\eta *}A_1^{\eta *}-D_2^{\eta *}B_1^{\eta *}&E_2^{\eta *}D_1-D_2^{\eta *}E_1\\
0&B_1A_1^{\eta *}-A_1B_1^{\eta *}&B_1D_1-A_1E_1\\
0&E_1^{\eta *}A_1^{\eta *}-D_1^{\eta *}B_1^{\eta *}&E_1^{\eta *}D_1-D_1^{\eta *}E_1
\end{pmatrix} =r\begin{pmatrix}
A_1\\
D_1^{\eta *}
\end{pmatrix},
\\
&r\begin{pmatrix}
0&B_1A_2^{\eta *}-A_1B_2^{\eta *}&B_1D_2-A_1E_2\\
0&E_1^{\eta *}A_2^{\eta *}-D_1^{\eta *}B_2^{\eta *}&E_1^{\eta *}D_2-D_1^{\eta *}E_2\\
A_1&B_2A_2^{\eta *}-A_2B_2^{\eta *}&B_2D_2-A_2E_2\\
D_1^{\eta *}&E_2^{\eta *}A_2^{\eta *}-D_2^{\eta *}B_2^{\eta *}&E_2^{\eta *}D_2-D_2^{\eta *}E_2\\
0&A_1^{\eta *}&D_1
\end{pmatrix}=2r\begin{pmatrix}
A_1\\
D_1^{\eta *}
\end{pmatrix},
\\[1mm]
&r\begin{pmatrix}
B_1A_2^{\eta *}+B_2A_1^{\eta *}-A_1B_2^{\eta *}-A_2B_1^{\eta *}&B_1D_2+B_2D_1-A_1E_2-A_2E_1\\
E_1^{\eta *}A_2^{\eta *}+E_2^{\eta *}A_1^{\eta *}-D_1^{\eta *}B_2^{\eta *}-D_2^{\eta *}B_1^{\eta *}&E_1^{\eta *}D_2+E_2^{\eta *}D_1-D_1^{\eta *}E_2-D_2^{\eta *}E_1
\end{pmatrix}=0.
\\[1mm]
&r\begin{pmatrix}
0&F_1&H_1\\
A_1&A_2&B_2F_1^{\eta *}\\
D_1^{\eta *}&D_2^{\eta *}&E_2^{\eta *}F_1^{\eta *}\\
0&A_1&B_1F_1^{\eta *}\\
0&D_1^{\eta *}&E_1^{\eta *}F_1^{\eta *}
\end{pmatrix}=r\begin{pmatrix}
0&A_1\\
0&D_1^{\eta *}\\
A_1&A_2\\
D_1^{\eta *}&D_2^{\eta *}\\
0&F_1
\end{pmatrix},
r\begin{pmatrix}
0&A_1&A_2&B_2F_1^{\eta *}+B_1F_2^{\eta *}\\
0&D_1^{\eta *}&D_2^{\eta *}&E_2^{\eta *}F_1^{\eta *}+E_1^{\eta *}F_2^{\eta *}\\
0&0&A_1&B_1F_1^{\eta *}\\
0&0&D_1^{\eta *}&E_1^{\eta *}F_1^{\eta *}\\
A_1&0&A_2&B_2F_1^{\eta *}\\
D_1^{\eta *}&0&D_2^{\eta *}&E_2^{\eta *}F_1^{\eta *}\\
0&0&F_1&H_1\\
0&F_1&F_2&H_2
\end{pmatrix}=r\begin{pmatrix}
0&A_1&A_2\\
0&D_1^{\eta *}&D_2^{\eta *}\\
0&0&A_1\\
0&0&D_1^{\eta *}\\
A_1&0&A_2\\
D_1^{\eta *}&0&D_2^{\eta *}\\
0&0&F_1\\
0&F_1&F_2
\end{pmatrix},
\\[1mm]
&r\begin{pmatrix}
0&0&A_1^{\eta *}&D_1&0&0\\
A_1^{\eta *}&D_1&A_2^{\eta *}&D_2&F_1^{\eta *}&0\\
A_2B_1^{\eta *}&A_2E_1&A_2B_2^{\eta *}&A_2E_2&B_2F_1^{\eta *}+B_1F_2^{\eta *}&A_1\\
D_2^{\eta *}B_1^{\eta *}&D_2^{\eta *}E_1&D_2^{\eta *}B_2^{\eta *}&D_2^{\eta *}E_2&E_2^{\eta *}F_1^{\eta *}+E_1^{\eta *}F_2^{\eta *}&D_1^{\eta *}\\
F_2B_1^{\eta *}&F_2E_1&F_2B_2^{\eta *}&F_2E_2&H_2&F_1
\end{pmatrix}
 =r\begin{pmatrix}
0&0&A_1^{\eta *}&D_1&0\\
A_1^{\eta *}&D_1&A_2^{\eta *}&D_2&F_1^{\eta *}
\end{pmatrix}+r\begin{pmatrix}
A_1\\
D_1^{\eta *}\\
F_1
\end{pmatrix}.
\end{align*}
\endgroup
In this case, all \(\eta\)-Hermitian solutions of system \eqref{4.2} are given by
\begin{align*}
X=\frac12({\widetilde{X}}_{1} + {\widetilde{X}}_{1}^{{\eta }^{ * }})
+\frac12({\widetilde{X}}_{2} + {\widetilde{X}}_{2}^{{\eta }^{ * }})\varepsilon,
\end{align*}
where
\begin{align*}
{\widetilde{X}}_{1}&=K_1+A_{22}V_3R_{N_{11}}R_{\overline A_1^{\eta *}},\\
{\widetilde{X}}_{2}&=K_2-\overline A_1^\dagger \overline A_2{\widetilde{X}}_{1}
-A_{22}V_3R_{N_{11}}N_1(\overline A_1^{\eta *})^\dagger
+L_{\overline A_1}V_5R_{\overline A_1^{\eta *}},\\
V_3&=V_3^{(0)}+L_{P_3}U_1+U_2R_{P_5},\\
U_2&=P_3^\dagger H_4L_{P_4}\widehat B_{22}^\dagger
+L_{P_3}\Gamma_1+\Gamma_2R_{\widehat B_{22}},\\
U_1&=\widehat C_3^\dagger R_{F_{11}}H_4P_5^\dagger
+L_{\widehat C_3}\Gamma_3+\Gamma_4R_{P_5},\\
V_5&=F_{11}^\dagger\bigl[H_4-F_{00}\widehat P_4U_1P_5
-P_3U_2\widehat Q_3(F_2^{\eta *}-\overline A_2^{\eta *}(\overline A_1^{\eta *})^\dagger F_1^{\eta *})\bigr]P_4^\dagger
+L_{F_{11}}\Gamma_5+\Gamma_6R_{P_4}.
\end{align*}
Here, \(\Gamma_j (j =1,\allowbreak \ldots,\allowbreak 6)\) are arbitrary and mutually independent matrices over \(\mathbb{H}\) of compatible sizes.

\par\noindent\textit{Proof.} By the multiplication and equality rules for dual quaternion matrices, system \eqref{4.2} is equivalent to the following system of quaternion matrix equations:
\begin{align*}
\begin{cases}
A_1X_1=B_1,\\
A_1X_2+A_2X_1=B_2,\\
X_1D_1=E_1,\\
X_1D_2+X_2D_1=E_2,\\
F_1X_1F^{\eta *}_1=H_1,\\
F_1X_1F^{\eta *}_2+F_1X_2F^{\eta *}_1+F_2X_1F^{\eta *}_1=H_2.
\end{cases}
\tag{4.3}\label{4.3}
\end{align*}
It remains to find the \(\eta\)-Hermitian solutions of \eqref{4.3}. Such solutions exist if and only if the system
\begin{align*}
\begin{cases}
\overline A_1\widetilde X_1=\overline B_1,\\
\overline A_1\widetilde X_2+\overline A_2\widetilde X_1=\overline B_2,\\
\widetilde X_1\overline A_1^{\eta *}=\overline B^{\eta *}_1,\\
\widetilde X_1\overline A^{\eta *}_2+\widetilde X_2\overline A^{\eta *}_1=\overline B^{\eta *}_2,\\
F_1\widetilde X_1F^{\eta *}_1=H_1,\\
F_1\widetilde X_1F^{\eta *}_2+F_1\widetilde X_2F^{\eta *}_1+F_2\widetilde X_1F^{\eta *}_1=H_2.
\end{cases}
\tag{4.4}\label{4.4}
\end{align*}
is consistent. Indeed, if \(X_1,\allowbreak X_2\) are \(\eta\)-Hermitian solutions of \eqref{4.3}, they also satisfy \eqref{4.4}. Conversely, if \(\widetilde X_1,\allowbreak \widetilde X_2\) solve \eqref{4.4}, then the following matrices are \(\eta\)-Hermitian solutions of \eqref{4.3}:
\begin{align*}
{X}_{1} = \frac{{\widetilde{X}}_{1} + {\widetilde{X}}_{1}^{{\eta }^{ * }}}{2},
{X}_{2} = \frac{{\widetilde{X}}_{2} + {\widetilde{X}}_{2}^{{\eta }^{ * }}}{2}.
\end{align*}
Furthermore, replacing \(A,\allowbreak B,\allowbreak C,\allowbreak D,\allowbreak E,\allowbreak F,\allowbreak G,\allowbreak H\) in system \eqref{1.1} by \(\overline A,\allowbreak \overline B,\allowbreak I_n,\allowbreak \overline A^{\eta *},\allowbreak \overline B^{\eta *},\allowbreak F,\allowbreak F^{\eta *},\allowbreak H\), respectively, and applying Theorem~\ref{Theorem 3.1} yields the stated necessary and sufficient conditions and the general \(\eta\)-Hermitian solution of \eqref{4.2}.

\section{Numerical Example}

\noindent In this section, we present a numerical experiment to illustrate the preceding results. All computations were performed in MATLAB R2026b.

\par\noindent\manualanchor{5.1}{Example 5.1}\textbf{Example 5.1} Consider system\eqref{1.1}, where \(A=A_1+A_2\varepsilon,\allowbreak \ldots,\allowbreak H=H_1+H_2\varepsilon\), and the components \({A}_{1},\allowbreak {A}_{2},\allowbreak \ldots ,\allowbreak {H}_{1},\allowbreak {H}_{2}\) are given by
\begin{align*}
A_1&=\begin{pmatrix}
0.10-0.10\mathbf i & -0.20\mathbf j-0.20\mathbf k & 0.20\mathbf j-0.20\mathbf k \\
0.20+0.20\mathbf i & 0.40\mathbf j-0.40\mathbf k & 0.40\mathbf j+0.40\mathbf k \\
0.20\mathbf j+0.20\mathbf k & 0.40-0.40\mathbf i & -0.40-0.40\mathbf i
\end{pmatrix},\\
A_2&=\begin{pmatrix}
-0.40\mathbf i-0.20\mathbf j+0.30\mathbf k & 0.30-0.20\mathbf i+0.10\mathbf j & 0.10+0.10\mathbf k \\
0.80-0.60\mathbf j-0.40\mathbf k & 0.40+0.60\mathbf i+0.20\mathbf k & 0.20\mathbf i-0.20\mathbf j \\
0.40+0.60\mathbf i+0.80\mathbf k & -0.20+0.60\mathbf j+0.40\mathbf k & 0.20\mathbf i+0.20\mathbf j
\end{pmatrix}.\\
B_1&=\begin{pmatrix}
1.40+0.60\mathbf i+0.90\mathbf j-0.10\mathbf k & -0.30+0.30\mathbf i-1.70\mathbf j-0.30\mathbf k & -0.50-1.50\mathbf i+0.70\mathbf j-0.50\mathbf k \\
-1.20+2.80\mathbf i+0.20\mathbf j+1.80\mathbf k & -0.60-0.60\mathbf i+0.60\mathbf j-3.40\mathbf k & 3.00-1.00\mathbf i+1.00\mathbf j+1.40\mathbf k \\
-1.80-0.20\mathbf i+2.80\mathbf j-1.20\mathbf k & 3.40-0.60\mathbf i-0.60\mathbf j-0.60\mathbf k & -1.40-1.00\mathbf i-1.00\mathbf j+3.00\mathbf k
\end{pmatrix}.\\
B_2&=\begin{pmatrix}
0.10+1.10\mathbf i+0.60\mathbf j-1.10\mathbf k & 1.60-0.40\mathbf i-0.80\mathbf j-0.80\mathbf k & -0.90-0.90\mathbf i-1.20\mathbf j \\
-2.20+0.20\mathbf i+2.20\mathbf j+1.20\mathbf k & 0.80+3.20\mathbf i+1.60\mathbf j-1.60\mathbf k & 1.80-1.80\mathbf i-2.40\mathbf k \\
-1.20-2.20\mathbf i+0.20\mathbf j-2.20\mathbf k & 1.60-1.60\mathbf i+3.20\mathbf j+0.80\mathbf k & 2.40-1.80\mathbf j+1.80\mathbf k
\end{pmatrix}.\\
C_1&=\begin{pmatrix}
0.20+0.20\mathbf i+0.40\mathbf k & 0.50+0.10\mathbf j-0.40\mathbf k & -0.20\mathbf i+0.40\mathbf j-0.20\mathbf k \\
-0.40+0.10\mathbf i-0.50\mathbf j & 0.40\mathbf i+0.20\mathbf j+0.20\mathbf k & -0.20+0.40\mathbf j+0.20\mathbf k \\
-0.20\mathbf i+0.20\mathbf j+0.40\mathbf k & 0.20-0.40\mathbf i+0.20\mathbf j & -0.40+0.40\mathbf i+0.80\mathbf k
\end{pmatrix}.\\
C_2&=\begin{pmatrix}
0.60-0.30\mathbf i+0.20\mathbf j+0.60\mathbf k & -0.60+0.20\mathbf i+0.60\mathbf j & -0.10-0.30\mathbf i+0.60\mathbf j \\
-0.60\mathbf j+0.40\mathbf k & -0.40-0.60\mathbf i-0.60\mathbf j+0.60\mathbf k & 0.30-0.20\mathbf i-0.30\mathbf j-0.30\mathbf k \\
0.40+0.30\mathbf j+0.60\mathbf k & 0.60\mathbf i+0.40\mathbf k & -0.60\mathbf i+0.20\mathbf j
\end{pmatrix}.\\
D_1&=\begin{pmatrix}
-0.10+0.10\mathbf k & 0.20\mathbf i-0.20\mathbf j & 0.20\mathbf i+0.20\mathbf j \\
0.20+0.20\mathbf k & -0.40\mathbf i-0.40\mathbf j & 0.40\mathbf i-0.40\mathbf j \\
0.20\mathbf i-0.20\mathbf j & 0.40-0.40\mathbf k & -0.40-0.40\mathbf k
\end{pmatrix}.\\
D_2&=\begin{pmatrix}
-0.40\mathbf i+0.30\mathbf j+0.60\mathbf k & -0.20-0.60\mathbf j+0.60\mathbf k & 0.60-0.40\mathbf k \\
-0.30+0.30\mathbf i-0.40\mathbf j & 0.60-0.20\mathbf k & 0.40-0.60\mathbf j-0.60\mathbf k \\
0.20\mathbf k & -0.30-0.10\mathbf j & -0.20\mathbf i+0.60\mathbf k
\end{pmatrix}.\\
E_1&=\begin{pmatrix}
1.14+0.84\mathbf i-0.78\mathbf j+0.72\mathbf k & 1.68-2.28\mathbf i-1.44\mathbf j-1.56\mathbf k & -1.56+1.44\mathbf i-2.28\mathbf j-1.68\mathbf k \\
-0.78+0.60\mathbf i-0.84\mathbf j-0.24\mathbf k & 1.20+1.56\mathbf i+0.48\mathbf j-1.68\mathbf k & -1.68-0.48\mathbf i+1.56\mathbf j-1.20\mathbf k \\
1.08-0.24\mathbf i+1.08\mathbf j-0.12\mathbf k & -0.48-2.16\mathbf i+0.24\mathbf j+2.16\mathbf k & 2.16-0.24\mathbf i-2.16\mathbf j+0.48\mathbf k
\end{pmatrix}.\\
E_2&=\begin{pmatrix}
-2.45-0.24\mathbf i-0.82\mathbf j+2.83\mathbf k & -0.12+3.10\mathbf i-2.78\mathbf j-2.18\mathbf k & -2.72-0.10\mathbf i+1.30\mathbf j-0.24\mathbf k \\
-1.23-2.89\mathbf i-1.13\mathbf j+3.13\mathbf k & -4.34+2.28\mathbf i-4.82\mathbf j-1.00\mathbf k & 0.26+3.38\mathbf i+2.10\mathbf j+2.90\mathbf k \\
4.57+5.02\mathbf i-2.54\mathbf j+2.31\mathbf k & 6.80-7.34\mathbf i-3.54\mathbf j-4.36\mathbf k & -3.64+2.46\mathbf i-5.54\mathbf j-3.56\mathbf k
\end{pmatrix}.\\
F_1&=\begin{pmatrix}
0.60+0.20\mathbf i-0.40\mathbf j & -0.40\mathbf i+0.10\mathbf j+0.30\mathbf k & 0.20-0.20\mathbf k \\
0.20\mathbf i+0.40\mathbf j+0.60\mathbf k & -0.20\mathbf i-0.20\mathbf j & 0.40+0.30\mathbf i+0.10\mathbf k \\
0.40+0.40\mathbf k & 0.20+0.60\mathbf i+0.40\mathbf k & -0.60+0.40\mathbf i+0.20\mathbf j
\end{pmatrix}.\\
F_2&=\begin{pmatrix}
0.40+0.20\mathbf i-0.50\mathbf k & -0.40+0.40\mathbf j-0.20\mathbf k & -0.20\mathbf i-0.40\mathbf j+0.40\mathbf k \\
0.40-0.20\mathbf j+0.20\mathbf k & 0.10+0.40\mathbf i-0.50\mathbf k & 0.40+0.20\mathbf i+0.20\mathbf j \\
-0.20\mathbf i+0.40\mathbf j+0.10\mathbf k & 0.20-0.20\mathbf i+0.20\mathbf j & 0.40-0.20\mathbf i+0.80\mathbf k
\end{pmatrix}.\\
G_1&=\begin{pmatrix}
-0.20+0.20\mathbf k & 0.40\mathbf i-0.40\mathbf j & 0.40\mathbf i+0.40\mathbf j \\
0.10+0.10\mathbf k & -0.20\mathbf i-0.20\mathbf j & 0.20\mathbf i-0.20\mathbf j \\
-0.20\mathbf i+0.20\mathbf j & -0.40+0.40\mathbf k & 0.40+0.40\mathbf k
\end{pmatrix}.\\
G_2&=\begin{pmatrix}
-0.20-0.20\mathbf i+0.20\mathbf j+0.20\mathbf k & -0.40+0.10\mathbf i-0.10\mathbf j+0.40\mathbf k & 0.40-0.20\mathbf i-0.20\mathbf j+0.40\mathbf k \\
0.40-0.20\mathbf i-0.20\mathbf j+0.40\mathbf k & -0.40-0.20\mathbf i-0.20\mathbf j-0.40\mathbf k & -0.40-0.40\mathbf i+0.40\mathbf j+0.40\mathbf k \\
-0.10+0.40\mathbf i-0.40\mathbf j+0.10\mathbf k & 0.20+0.20\mathbf i-0.20\mathbf j-0.20\mathbf k & 0.40+0.20\mathbf i+0.20\mathbf j+0.40\mathbf k
\end{pmatrix}.\\
H_1&=\begin{pmatrix}
-0.16+0.14\mathbf i-0.52\mathbf j-0.42\mathbf k & 0.28+0.32\mathbf i+0.84\mathbf j-1.04\mathbf k & -1.04-0.84\mathbf i+0.32\mathbf j-0.28\mathbf k \\
0.63+0.41\mathbf i+0.31\mathbf j+0.01\mathbf k & 0.82-1.26\mathbf i-0.02\mathbf j+0.62\mathbf k & 0.62+0.02\mathbf i-1.26\mathbf j-0.82\mathbf k \\
0.22+0.42\mathbf i-0.34\mathbf j+0.34\mathbf k & 0.84-0.44\mathbf i-0.68\mathbf j-0.68\mathbf k & -0.68+0.68\mathbf i-0.44\mathbf j-0.84\mathbf k
\end{pmatrix}.\\
H_2&=\begin{pmatrix}
1.99-1.11\mathbf i+0.65\mathbf j-1.37\mathbf k & -2.52-1.16\mathbf i+1.66\mathbf j+1.90\mathbf k & 2.50-0.58\mathbf i+1.66\mathbf j+2.82\mathbf k \\
-0.98-0.88\mathbf i+1.08\mathbf j+0.38\mathbf k & -1.61+2.59\mathbf i+1.73\mathbf j+0.57\mathbf k & -1.02-4.22\mathbf i+3.22\mathbf j+1.46\mathbf k \\
2.35-2.09\mathbf i+0.61\mathbf j+0.69\mathbf k & -3.28-3.20\mathbf i+1.20\mathbf j+0.56\mathbf k & -0.10-3.78\mathbf i-1.70\mathbf j+2.38\mathbf k
\end{pmatrix}.
\end{align*}
Exact computation with rational quaternion coefficients verifies that \eqref{3.4}, \eqref{3.5}, and \eqref{3.6} hold. Hence, by Theorem~\ref{Theorem 3.1}, the system is consistent, and its general solution can be expressed as \(X=X_1+X_2\varepsilon\), where
\begin{align*}
\begin{gathered}
X_1\\
X_2
\end{gathered}
&
\begin{aligned}
={}&S_{1}+S_{2}\Gamma_{11}S_{3},\\[1mm]
={}&S_{4}+S_{5}\Gamma_{11}S_{6}
+S_{7}\Gamma_{11}S_{8}
+S_{9}\Gamma_{14}S_{10}
+S_{11}\Gamma_{15}S_{12}
+S_{13}\Gamma_{17}S_{14}.
\end{aligned}
\tag{5.1}\label{5.1}\\[1mm]
S_{1}
&\approx\begin{pmatrix}
-1.65+2.10\mathbf i+1.44\mathbf j-0.10\mathbf k
& 0.90-0.44\mathbf i-0.90\mathbf j-2.35\mathbf k
& -0.78-2.05\mathbf i+1.83\mathbf j+0.95\mathbf k \\
-1.10-1.56\mathbf i+1.90\mathbf j+0.65\mathbf k
& 1.65+1.10\mathbf i+0.44\mathbf j-0.90\mathbf k
& -0.05-1.17\mathbf i-1.95\mathbf j+1.78\mathbf k \\
0.22-0.95\mathbf i-2.17\mathbf j+2.05\mathbf k
& -1.95+2.17\mathbf i+1.05\mathbf j-0.22\mathbf k
& 0.91+0.02\mathbf i-1.11\mathbf j-2.02\mathbf k
\end{pmatrix},\\[1mm]
S_{2}
&\approx\begin{pmatrix}
1.00 & 1.00\mathbf k & 0.50\mathbf j \\
-1.00\mathbf k & 1.00 & 0.50\mathbf i \\
-0.50\mathbf j & -0.50\mathbf i & 0.25
\end{pmatrix},
\quad
S_{3}\approx\begin{pmatrix}
0.20 & -0.20\mathbf k & -0.10\mathbf j \\
0.20\mathbf k & 0.20 & 0.10\mathbf i \\
0.10\mathbf j & -0.10\mathbf i & 0.05
\end{pmatrix},\\[1mm]
S_{4}
&\approx\begin{pmatrix}
-0.98-0.53\mathbf i-1.04\mathbf j+0.89\mathbf k
& -0.37+1.14\mathbf j-1.17\mathbf k
& 2.19-1.15\mathbf i+0.06\mathbf j-0.68\mathbf k \\
1.63+0.11\mathbf i+0.68\mathbf j-1.58\mathbf k
& 1.27-1.01\mathbf i+0.15\mathbf j+1.63\mathbf k
& 0.40+1.28\mathbf i-0.22\mathbf j+0.74\mathbf k \\
0.74+1.93\mathbf i+0.32\mathbf j+1.75\mathbf k
& 0.09-0.25\mathbf i-2.44\mathbf j-0.26\mathbf k
& -1.80+0.10\mathbf i+1.78\mathbf j-1.26\mathbf k
\end{pmatrix},\\[1mm]
S_{5}
&\approx\begin{pmatrix}
1.00-1.00\mathbf i-1.00\mathbf j-1.00\mathbf k
& 1.00-1.00\mathbf i+1.00\mathbf j+1.00\mathbf k
& 0.50+0.50\mathbf i+0.50\mathbf j-0.50\mathbf k \\
2.00+2.00\mathbf i-2.00\mathbf j+2.00\mathbf k
& -2.00-2.00\mathbf i-2.00\mathbf j+2.00\mathbf k
& 1.00-1.00\mathbf i+1.00\mathbf j+1.00\mathbf k \\
-2.00+2.00\mathbf i-2.00\mathbf j-2.00\mathbf k
& 2.00-2.00\mathbf i-2.00\mathbf j-2.00\mathbf k
& 1.00+1.00\mathbf i-1.00\mathbf j+1.00\mathbf k
\end{pmatrix},\\[1mm]
S_{6}
&\approx\begin{pmatrix}
-0.05 & 0.05\mathbf k & 0.02\mathbf j \\
-0.05\mathbf k & -0.05 & -0.02\mathbf i \\
-0.02\mathbf j & 0.02\mathbf i & -0.01
\end{pmatrix},
\quad
S_{7}\approx\begin{pmatrix}
1.00 & 1.00\mathbf k & 0.50\mathbf j \\
-1.00\mathbf k & 1.00 & 0.50\mathbf i \\
-0.50\mathbf j & -0.50\mathbf i & 0.25
\end{pmatrix},
\quad
S_{8}\approx\begin{pmatrix}
0.20\mathbf j & 0.10\mathbf i & -0.20 \\
-0.20\mathbf i & 0.10\mathbf j & -0.20\mathbf k \\
-0.10 & -0.05\mathbf k & -0.10\mathbf j
\end{pmatrix},\\[1mm]
S_{9}
&\approx\begin{pmatrix}
1.00 & 1.00\mathbf k & 0.50\mathbf j \\
-1.00\mathbf k & 1.00 & 0.50\mathbf i \\
-0.50\mathbf j & -0.50\mathbf i & 0.25
\end{pmatrix},
\quad
S_{10}\approx\begin{pmatrix}
0.20 & -0.20\mathbf k & -0.10\mathbf j \\
0.20\mathbf k & 0.20 & 0.10\mathbf i \\
0.10\mathbf j & -0.10\mathbf i & 0.05
\end{pmatrix},
\quad
S_{11}\approx\begin{pmatrix}
1.00 & 0.25\mathbf k & -0.25\mathbf j \\
-0.25\mathbf k & 0.63 & 0.50\mathbf i \\
0.25\mathbf j & -0.50\mathbf i & 0.63
\end{pmatrix},\\[1mm]
S_{12}
&\approx\begin{pmatrix}
0.40 & -0.40\mathbf k & -0.20\mathbf j \\
0.40\mathbf k & 0.40 & 0.20\mathbf i \\
0.20\mathbf j & -0.20\mathbf i & 0.10
\end{pmatrix},
\quad
S_{13}\approx\begin{pmatrix}
1.00 & 1.00\mathbf k & 0.50\mathbf j \\
-1.00\mathbf k & 1.00 & 0.50\mathbf i \\
-0.50\mathbf j & -0.50\mathbf i & 0.25
\end{pmatrix},
\quad
S_{14}\approx\begin{pmatrix}
0.25 & -0.10\mathbf k & -0.20\mathbf j \\
0.10\mathbf k & 0.40 & -0.10\mathbf i \\
0.20\mathbf j & 0.10\mathbf i & 0.25
\end{pmatrix}.
\end{align*}
Here, \(\Gamma_{11},\allowbreak \Gamma_{14},\allowbreak \Gamma_{15},\allowbreak \Gamma_{17}\in\mathbb H^{3\times3}\) are arbitrary and independent. Zero terms are omitted, and coefficients are displayed to two decimal places; all computations use unrounded values.
Let \(u=1+\mathbf i+\mathbf j+\mathbf k\in\mathbb H\), and choose the four remaining free matrices as
\begin{align*}
\Gamma_j=\frac{j}{10}uI_3, j\in\{11,14,15,17\},
\end{align*}
Evaluating \eqref{5.1} with these parameter values and the unrounded coefficients gives a particular solution \(Z=Z_1+Z_2\varepsilon\), where

\begin{align*}
Z_1&\approx\begin{pmatrix}
-1.71+2.59\mathbf i+1.82\mathbf j-0.04\mathbf k & 0.96-0.82\mathbf i-0.41\mathbf j-2.29\mathbf k & -0.59-2.02\mathbf i+1.85\mathbf j+0.71\mathbf k \\
-1.04-1.18\mathbf i+1.41\mathbf j+0.71\mathbf k & 1.71+1.59\mathbf i+0.82\mathbf j-0.96\mathbf k & -0.29-1.15\mathbf i-1.98\mathbf j+1.59\mathbf k \\
0.41-0.98\mathbf i-2.15\mathbf j+2.29\mathbf k & -1.71+2.15\mathbf i+1.02\mathbf j-0.41\mathbf k & 0.93+0.15\mathbf i-1.21\mathbf j-2.01\mathbf k
\end{pmatrix}.\\
Z_2&\approx\begin{pmatrix}
-1.04+1.24\mathbf i+0.63\mathbf j+2.18\mathbf k & -0.82-2.25\mathbf i+2.99\mathbf j-1.18\mathbf k & 2.85-0.73\mathbf i-0.73\mathbf j-1.65\mathbf k \\
2.64+1.33\mathbf i-1.75\mathbf j-1.28\mathbf k & 1.51+1.49\mathbf i+1.95\mathbf j+2.36\mathbf k & -0.90+0.61\mathbf i-0.50\mathbf j+0.30\mathbf k \\
1.13+1.80\mathbf i+1.57\mathbf j+2.31\mathbf k & 0.69-1.46\mathbf i-1.70\mathbf j-0.94\mathbf k & -1.59+0.42\mathbf i+1.67\mathbf j-1.31\mathbf k
\end{pmatrix}.
\end{align*}
The particular solution is displayed to two decimal places, while its unrounded values are used to compute the following Frobenius norm residuals of the six component equations:
\begin{align*}
\begin{aligned}
\|A_1Z_1-B_1\|_F&\approx 1.2855\times10^{-15},\\
\|A_1Z_2+A_2Z_1-B_2\|_F&\approx 1.3947\times10^{-15},\\
\|C_1Z_1D_1-E_1\|_F&\approx 1.6317\times10^{-15},\\
\|C_1Z_1D_2+C_1Z_2D_1+C_2Z_1D_1-E_2\|_F&\approx 2.3263\times10^{-15},\\
\|F_1Z_1G_1-H_1\|_F&\approx 8.0342\times10^{-16},\\
\|F_1Z_1G_2+F_1Z_2G_1+F_2Z_1G_1-H_2\|_F&\approx 2.7823\times10^{-15}.
\end{aligned}
\tag{5.2}\label{5.2}
\end{align*}
which confirm the accuracy and feasibility of the proposed solution for the dual quaternion matrix equation system \eqref{1.1}.

\section{Application}

\noindent In this section, we discuss the application of the dual quaternion matrix system \eqref{1.1} to the encryption and decryption of two color images and illustrate it with a numerical example. A color image can be represented by a pure quaternion matrix. Since the standard and infinitesimal parts of a dual quaternion matrix are both quaternion matrices, a single dual quaternion matrix can represent two color images. Encryption generates the ciphertext and auxiliary keys using system \eqref{3.11}, while decryption recovers the images using the solvability conditions and general solution in Theorem~\ref{Theorem 3.1}. Figure~\ref{Fig. 6.1} illustrates the encryption and decryption procedures.

For \(A\in\mathbb H^{m\times n}\), let \(\operatorname{Re}A\) and \(\operatorname{Im}A\) denote its real and imaginary parts, respectively. In this example, let \(A_i,\allowbreak C_i,\allowbreak D_i,\allowbreak F_i,\allowbreak G_i,\allowbreak (i=1,\allowbreak 2)\), be the given encryption matrices, and let \(X_1,\allowbreak X_2\) represent the two input images. Substitution into \eqref{3.11} yields the encrypted images \(\operatorname{Im}H_1,\allowbreak \operatorname{Im}H_2\) and the auxiliary keys \(B_1,\allowbreak B_2,\allowbreak E_1,\allowbreak E_2,\allowbreak \operatorname{Re}H_1,\allowbreak \operatorname{Re}H_2\). The encryption matrices may be made public, whereas the auxiliary keys are supplied only to the authorized recipient. For decryption, the recipient reconstructs system \eqref{1.1} from these data, checks its consistency, and obtains the recovered images using Theorem~\ref{Theorem 3.1}. Algorithms~\ref{Algorithm 1} and~\ref{Algorithm 2} describe the encryption and decryption procedures, respectively, and Fig.~\ref{Fig. 6.2} presents the image results.

\par\noindent\textit{Remark} In this example, the encryption matrices are selected to satisfy
 \(r\begin{pmatrix}A_1\\C_1\\F_1\end{pmatrix}=n,\ r(D_1)=r(G_1)=n.\)
 This ensures a unique common solution, so setting all free parameter matrices to zero recovers the input images. This condition is sufficient for recovery; encryption itself requires only compatible matrix sizes.
\par\vspace{5pt}
\begingroup
\setlength{\parskip}{0pt}
\noindent\begin{minipage}{\linewidth}
\centering
\includegraphics[width=1\linewidth]{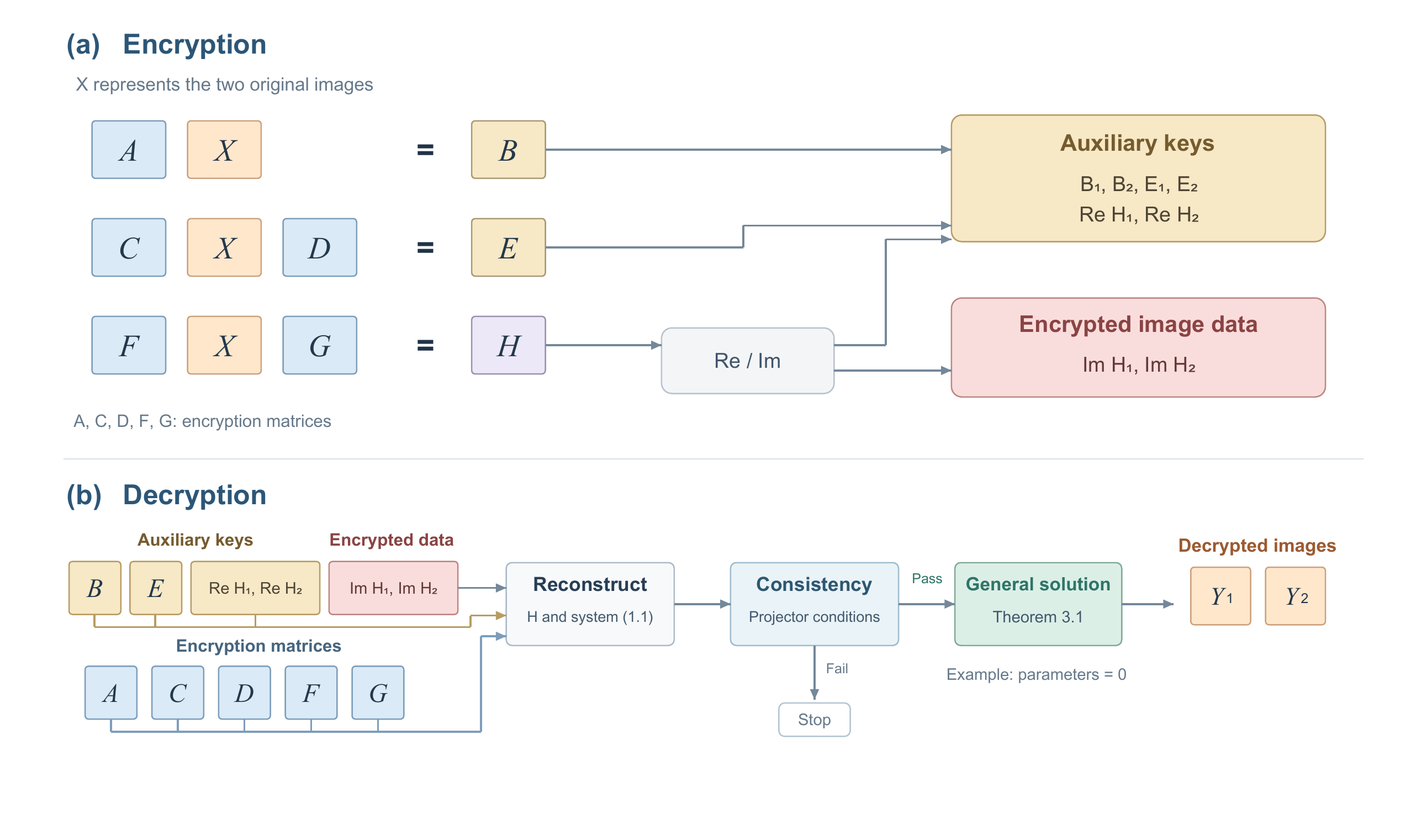}
\par\vspace{0pt}
\begin{minipage}{\linewidth}
\footnotesize\raggedright\manualanchor{6.1}{Fig. 6.1}\textbf{Fig. 6.1}\quad Encryption and decryption model\par
\end{minipage}
\end{minipage}
\par\vspace{15pt}
\noindent\begin{minipage}{\linewidth}
\normalsize\setlength{\parskip}{0pt}
\hrule height 0.6pt\smallskip
\manualanchor{1}{Algorithm 1}\textbf{Algorithm 1:} Encryption.\par\smallskip\hrule height 0.35pt\smallskip
\begin{enumerate}[leftmargin=2.7em,labelsep=0.45em,itemsep=5pt,parsep=0pt,topsep=2pt]
\item \textbf{Input:} Two original color images and encryption matrices \(A_i,\allowbreak C_i,\allowbreak D_i,\allowbreak F_i,\allowbreak G_i\), \(i=1,\allowbreak 2\), of compatible sizes.
\item Represent the two images by pure quaternion matrices \(X_1,\allowbreak X_2\) and form \(X=X_1+X_2\varepsilon\).
\item Compute \(B_1,\allowbreak B_2,\allowbreak E_1,\allowbreak E_2,\allowbreak H_1,\allowbreak H_2\) using system \eqref{3.11}.
\item Take \(\operatorname{Im}H_1,\allowbreak \operatorname{Im}H_2\) as the two encrypted images and retain \(B_1,\allowbreak B_2,\allowbreak E_1,\allowbreak E_2,\allowbreak \operatorname{Re}H_1,\allowbreak \operatorname{Re}H_2\) as the auxiliary keys.
\item \textbf{Output:} Two encrypted color images and the auxiliary keys.
\end{enumerate}\vspace{2pt}\hrule height 0.6pt
\end{minipage}
\par\vspace{10pt}
\noindent\begin{minipage}{\linewidth}
\normalsize\setlength{\parskip}{0pt}
\hrule height 0.6pt\smallskip
\manualanchor{2}{Algorithm 2}\textbf{Algorithm 2:} Decryption.\par\smallskip\hrule height 0.35pt\smallskip
\begin{enumerate}[leftmargin=2.7em,labelsep=0.45em,itemsep=5pt,parsep=0pt,topsep=2pt]
\item \textbf{Input:} The encryption matrices, auxiliary keys, and two encrypted color images.
\item Combine the encrypted data \(\operatorname{Im}H_i\) with the keys \(\operatorname{Re}H_i\) to reconstruct \(H_i\), \(i=1,\allowbreak 2\).
\item Assemble system \eqref{1.1} using \(B_i,\allowbreak E_i,\allowbreak H_i\) and the encryption matrices. Check the projector conditions in Theorem~\ref{Theorem 3.1}; if they are not satisfied, stop.
\item If these conditions hold, compute \(Y_1,\allowbreak Y_2\) from the general solution in Theorem~\ref{Theorem 3.1}, setting all free parameter matrices to zero as justified by the preceding remark.
\item Convert \(Y_1,\allowbreak Y_2\) into two decrypted color images using the same quaternion encoding as for the inputs.
\item \textbf{Output:} Two decrypted color images.
\end{enumerate}\vspace{2pt}\hrule height 0.6pt
\end{minipage}
\par\endgroup
\clearpage

We assess the decrypted images using PSNR (peak signal-to-noise ratio), SSIM (structural similarity index measure), FSIM (feature similarity index measure), and the number of mismatched RGB channel values (Mismatched RGB values). Table~\ref{Table 6.1} shows that SSIM and FSIM reach 1.00 at the reported precision for both images, while PSNR reaches 276.62 dB for Image 1 and 253.09 dB for Image 2. Neither image contains any mismatched RGB channel values, confirming exact recovery of the input eight-bit RGB images and demonstrating the application of Theorem~\ref{Theorem 3.1} to image decryption.
\par\vspace{10pt}
\begingroup
\setlength{\parskip}{0pt}
\noindent\begin{minipage}{\linewidth}
\noindent\begin{minipage}{\linewidth}
\centering
\includegraphics[width=\linewidth,height=0.76\textheight,keepaspectratio]{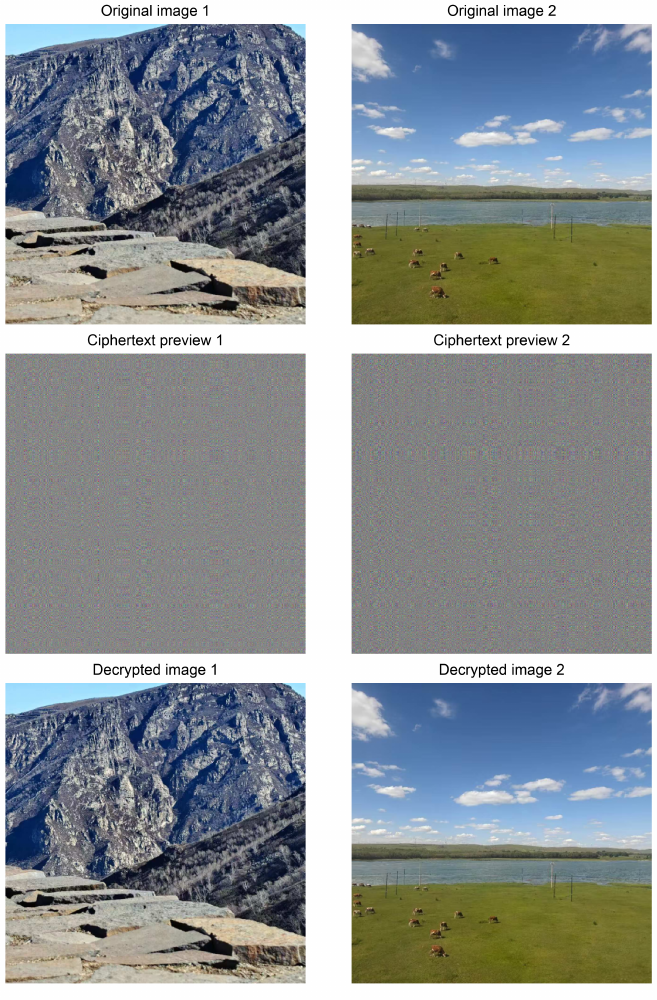}
\par\vspace{0pt}
\begin{minipage}{1\linewidth}
\footnotesize\raggedright\manualanchor{6.2}{Fig. 6.2}\textbf{Fig. 6.2}\quad Original (top), encrypted (middle), and decrypted (bottom) images\par
\end{minipage}
\end{minipage}
\par\vspace{10pt}
\noindent\begin{minipage}{\linewidth}
\normalsize\raggedright
\renewcommand{\arraystretch}{1.2}
\begin{tabular*}{\linewidth}{@{\extracolsep{\fill}}lrrrr@{}}
\hline
Image & SSIM & FSIM & PSNR & Mismatched RGB values \\ \hline
Image 1 & 1.00 & 1.00 & 276.62 & 0 \\
Image 2 & 1.00 & 1.00 & 253.09 & 0 \\ \hline
\end{tabular*}
\par\vspace{5pt}
\footnotesize\raggedright\manualanchor{6.1}{Table 6.1}\textbf{Table 6.1}\quad Image reconstruction quality\par
\end{minipage}
\end{minipage}
\par\endgroup

\clearpage
\section{Conclusion}

\noindent Using Moore--Penrose inverses and rank identities over the quaternion algebra, we have established equivalent projector and block rank conditions for the consistency of the dual quaternion matrix systems\eqref{1.1} and \eqref{1.2}, together with explicit formulas for their general solutions. These results extend the solvability analysis to systems containing an additional two-sided constraint. By specializing the main theorem, we have obtained corresponding results for systems with separate left and right constraints and their \(\eta\)-Hermitian solutions. A numerical example illustrates the accuracy of the computed solutions, and an application to color image encryption and decryption demonstrates the practical use of the system. Future research may consider matrix systems over other algebraic structures, such as the split quaternion algebra.

\section*{References}
\phantomsection
\addcontentsline{toc}{section}{References}

\par\begingroup\normalsize\hangindent=1.5em\hangafter=1 \noindent \hypertarget{ref:adlersl1995}{}Adler SL (1995) Quaternionic Quantum Mechanics and Quantum Fields. Oxford University Press, Cary\par\endgroup

\par\begingroup\normalsize\hangindent=1.5em\hangafter=1 \noindent \hypertarget{ref:caixkeylicmac2026}{}Cai X, Ke Y, Li C, Ma C (2026) Efficient Finite-Iteration Algorithms for Generalized Coupled Sylvester Dual Quaternion Matrix Equations with Application to Color Image Simultaneous Restoration. Journal of Scientific Computing 107, 69. \url{https://doi.org/10.1007/s10915-026-03227-6}\par\endgroup

\par\begingroup\normalsize\hangindent=1.5em\hangafter=1 \noindent \hypertarget{ref:chenywangqwxielm2024}{}Chen Y, Wang QW, Xie LM (2024) Dual quaternion matrix equation \({AXB} = C\) with applications. Symmetry 16, 287. \url{https://doi.org/10.3390/sym16030287}\par\endgroup

\par\begingroup\normalsize\hangindent=1.5em\hangafter=1 \noindent \hypertarget{ref:cheongtookcmandicdp2011}{}Cheong Took C, Mandic DP (2011) Augmented second-order statistics of quaternion random signals. Signal Process 91:214--224. \url{https://doi.org/10.1016/j.sigpro.2010.06.024}\par\endgroup

\par\begingroup\normalsize\hangindent=1.5em\hangafter=1 \noindent \hypertarget{ref:cheongtookcmandicdpzhangf2011}{}Cheong Took C, Mandic DP, Zhang F (2011) On the unitary diagonalisation of a special class of quaternion matrices. Appl Math Lett 24:1806--1809. \url{https://doi.org/10.1016/j.aml.2011.04.038}\par\endgroup

\par\begingroup\normalsize\hangindent=1.5em\hangafter=1 \noindent \hypertarget{ref:cliffordwk1873}{}Clifford WK (1873) Preliminary sketch of bi-quaternions. Proc. Lond. Math. Soc. 4, 381-395.\par\endgroup

\par\begingroup\normalsize\hangindent=1.5em\hangafter=1 \noindent \hypertarget{ref:daniilidisk1999}{}Daniilidis K (1999) Hand-eye calibration using dual quaternions. Int. J. Robot. Res. 18, 286-298. \url{https://doi.org/10.1177/02783649922066213}\par\endgroup

\par\begingroup\normalsize\hangindent=1.5em\hangafter=1 \noindent \hypertarget{ref:gaozhwangqw2026}{}Gao ZH, Wang QW (2026) L-structure method for solving special classes of solutions to dual quaternion linear matrix systems. Computational and Applied Mathematics 45, 299. \url{https://doi.org/10.1007/s40314-026-03706-4}\par\endgroup

\par\begingroup\normalsize\hangindent=1.5em\hangafter=1 \noindent \hypertarget{ref:gaozhwangqwxielm2026}{}Gao ZH, Wang QW, Xie LM (2026) A novel Moore--Penrose inverse to dual quaternion matrices with applications. Applied Mathematics Letters 172, 109727. \url{https://doi.org/10.1016/j.aml.2025.109727}\par\endgroup

\par\begingroup\normalsize\hangindent=1.5em\hangafter=1 \noindent \hypertarget{ref:hamiltonwr1853}{}Hamilton WR (1853) Lectures on Quaternions. Hodges and Smith, Dublin\par\endgroup

\par\begingroup\normalsize\hangindent=1.5em\hangafter=1 \noindent \hypertarget{ref:hezhwangqw2015}{}He ZH, Wang QW (2015) The general solutions to some systems of matrix equations. Linear Multilinear Algebra 63, 2017-2032. \url{https://doi.org/10.1080/03081087.2014.896361}\par\endgroup

\par\begingroup\normalsize\hangindent=1.5em\hangafter=1 \noindent \hypertarget{ref:jahanchahiccheongtookcmandicdp2013}{}Jahanchahi C, Cheong Took C, Mandic DP (2013) A class of quaternion valued affine projection algorithms. Signal Processing 93, 1712-1723. \url{https://doi.org/10.1016/j.sigpro.2012.12.019}\par\endgroup

\par\begingroup\normalsize\hangindent=1.5em\hangafter=1 \noindent \hypertarget{ref:jinlxwangqwxielm2025}{}Jin LX, Wang QW, Xie LM (2025) Two systems of dual quaternion matrix equations with applications. Computational and Applied Mathematics, 44(7): 378. \url{https://doi.org/10.1007/s40314-025-03342-4}\par\endgroup

\par\begingroup\normalsize\hangindent=1.5em\hangafter=1 \noindent \hypertarget{ref:kyrcheiii2018}{}Kyrchei II (2018) Cramer's rules for Sylvester quaternion matrix equation and its special cases. Advances in Applied Clifford Algebras, 28(5): 90. \url{https://doi.org/10.1007/s00006-018-0909-0}\par\endgroup

\par\begingroup\normalsize\hangindent=1.5em\hangafter=1 \noindent \hypertarget{ref:licwangqw2026}{}Li C, Wang QW (2026) A Sylvester-Type Matrix Equation over the Dual Quaternion Algebra and Its Application. Symmetry 18(10), 1662. \url{https://doi.org/10.3390/sym18101662}\par\endgroup

\par\begingroup\normalsize\hangindent=1.5em\hangafter=1 \noindent \hypertarget{ref:lixluqhuangzlik2025}{}Li X, Lu Q, Huang Z, Li K (2025) Robust torque-computed control for a robot manipulator with unit dual quaternion. IEEE Trans. Ind. Electron. 72, 10728-10738. \url{https://doi.org/10.1109/TIE.2025.3552269}\par\endgroup

\par\begingroup\normalsize\hangindent=1.5em\hangafter=1 \noindent \hypertarget{ref:liyliyliuxshaon2026a}{}Li Y, Li Y, Liu X, Shao N (2026a) Solutions of the Dual Quaternion Matrix Equation \(AXB=C\). Communications on Applied Mathematics and Computation 8, 1268--1282. \url{https://doi.org/10.1007/s42967-025-00498-y}\par\endgroup

\par\begingroup\normalsize\hangindent=1.5em\hangafter=1 \noindent \hypertarget{ref:liyfwangqwgaozh2026b}{}Li YF, Wang QW, Gao ZH (2026b) The solvability and general solutions to two dual quaternion matrix equations with applications. International Journal of Computer Mathematics 103(4), 898--920. \url{https://doi.org/10.1080/00207160.2025.2581716}\par\endgroup

\par\begingroup\normalsize\hangindent=1.5em\hangafter=1 \noindent \hypertarget{ref:liulswangqwmehanyms2022}{}Liu LS, Wang QW, Mehany MS (2022) A Sylvester-type matrix equation over the Hamilton quaternions with an application. Mathematics, 10(10): 1758. \url{https://doi.org/10.3390/math10101758}\par\endgroup

\par\begingroup\normalsize\hangindent=1.5em\hangafter=1 \noindent \hypertarget{ref:marsagliagstyangph1974}{}Marsaglia G, Styan GPH (1974) Equalities and inequalities for ranks of matrices. Linear and Multilinear Algebra, 2(3): 269--292. \url{https://doi.org/10.1080/03081087408817070}\par\endgroup

\par\begingroup\normalsize\hangindent=1.5em\hangafter=1 \noindent \hypertarget{ref:miaojkouki2022}{}Miao J, Kou KI (2022) Color image recovery using low-rank quaternion matrix completion algorithm. IEEE Trans. Image Process. 31, 190-201. \url{https://doi.org/10.1109/TIP.2021.3128321}\par\endgroup

\par\begingroup\normalsize\hangindent=1.5em\hangafter=1 \noindent \hypertarget{ref:penroser1955}{}Penrose R (1955) A generalized inverse for matrices. Math. Proc. Camb. Philos. Soc. 51, 406-413. \url{https://doi.org/10.1017/S0305004100030401}\par\endgroup

\par\begingroup\normalsize\hangindent=1.5em\hangafter=1 \noindent \hypertarget{ref:qilqcuicf2024}{}Qi LQ, Cui CF (2024) Eigenvalues of dual Hermitian matrices with application in formation control. SIAM J. Matrix Anal. Appl. 45, 2135-2154. \url{https://doi.org/10.1137/24M1652234}\par\endgroup

\par\begingroup\normalsize\hangindent=1.5em\hangafter=1 \noindent \hypertarget{ref:qilqwangxkluozy2023}{}Qi LQ, Wang XK, Luo ZY (2023) Dual quaternion matrices in multi-agent formation control. Commun. Math. Sci. 21, 1865-1874. \url{https://doi.org/10.4310/CMS.2023.v21.n7.a5}\par\endgroup

\par\begingroup\normalsize\hangindent=1.5em\hangafter=1 \noindent \hypertarget{ref:wangqwgaojl2025}{}Wang QW, Gao JL (2025) A Comprehensive Review on the Generalized Sylvester Equation \({AX} - {YB} = C\) . Symmetry 17, 1686. \url{https://doi.org/10.3390/sym17101686}\par\endgroup

\par\begingroup\normalsize\hangindent=1.5em\hangafter=1 \noindent \hypertarget{ref:wangqwgaojl2026}{}Wang QW, Gao JL (2026) A Review on Solving Sylvester-Type Equations. Symmetry 18, 984. \url{https://doi.org/10.3390/sym18060984}\par\endgroup

\par\begingroup\normalsize\hangindent=1.5em\hangafter=1 \noindent \hypertarget{ref:wangqwgaozhgaojl2025}{}Wang QW, Gao ZH, Gao JL (2025) A comprehensive review on solving the system of equations \({AX} = C\) and XB = D. Symmetry 17, 625. \url{https://doi.org/10.3390/sym17040625}\par\endgroup

\par\begingroup\normalsize\hangindent=1.5em\hangafter=1 \noindent \hypertarget{ref:xielmwangqw2025}{}Xie LM, Wang QW (2025) Some novel results on a classical system of matrix equations over the dual quaternion algebra. Filomat 39, 1477-1490. \url{https://doi.org/10.2298/FIL2505477X}\par\endgroup

\par\begingroup\normalsize\hangindent=1.5em\hangafter=1 \noindent \hypertarget{ref:zhangyliytaorwangt2025}{}Zhang Y, Li Y, Tao R, Wang T (2025) Solving dual quaternion matrix equation \(AX-YB=C\). Filomat 39(20), 6919--6930. \url{https://doi.org/10.2298/FIL2520919Z}\par\endgroup

\par\begingroup\normalsize\hangindent=1.5em\hangafter=1 \noindent \hypertarget{ref:zhuhngmk2025}{}Zhu H, Ng MK (2025) The subspace constrained least squares solution of unit dual quaternion vector equations and its application to hand-eye calibration. J. Sci. Comput. 103, 49. \url{https://doi.org/10.1007/s10915-025-02866-5}\par\endgroup

\par\begingroup\normalsize\hangindent=1.5em\hangafter=1 \noindent \hypertarget{ref:zhuljwangqwkouzl2025}{}Zhu LJ, Wang QW, Kou ZL (2025) The least-norm solution to a matrix equation over the dual Quaterion algebra. Symmetry 17, 267. \url{https://doi.org/10.3390/sym17020267}\par\endgroup

\par\begingroup\normalsize\hangindent=1.5em\hangafter=1 \noindent \hypertarget{ref:zhux2026}{}Zhu X (2026) Higher quaternion matrix equations with applications. Comput. Appl. Math. 45, 68. \url{https://doi.org/10.1007/s40314-025-03462-x}\par\endgroup
\end{document}